\documentclass[sn-basic,Numbered]{sn-jnl}% Basic Springer Nature Reference Style
\usepackage[T1]{fontenc}%
\usepackage{graphicx}%
\usepackage{multirow}%
\usepackage{amsmath,amssymb,amsfonts}%
\usepackage{amsthm}%
\usepackage{mathrsfs}%
\usepackage[title]{appendix}%
\usepackage{xcolor}%
\usepackage{textcomp}%
\usepackage{manyfoot}%
\usepackage{booktabs}%
\usepackage{algorithm}%
\usepackage{algorithmicx}%
\usepackage{algpseudocode}%
\usepackage{listings}%
\usepackage{float}
\usepackage{natbib}
\usepackage{stmaryrd}
\usepackage{subcaption}
\theoremstyle{thmstyleone}%
\newtheorem{theorem}{Theorem}%  meant for continuous numbers
\newtheorem{proposition}[theorem]{Proposition}% 
\newtheorem{corollary}[theorem]{Corollary}%

\theoremstyle{thmstyletwo}%
\newtheorem{example}{Example}%
\newtheorem{remark}{Remark}%

\theoremstyle{thmstylethree}%
\newtheorem{definition}{Definition}%

\begin{document}

\title[Outer Approximation Algorithms for SDPs]{Iterative Outer Approximation Algorithms for Semidefinite Programming via Block Factor-Width-Two Matrices}


\author*[1]{\fnm{Youssef} \sur{Essousy}}\email{youssef.essoussy@um6p.ma}

\author[1]{\fnm{Mohammed Khalil} \sur{Ferradi}}\email{khalil.ferradi@um6p.ma}

%\equalcont{
%}

\affil[1]{\orgdiv{College of Computing}, \orgname{Mohammed VI Polytechnic University},
\orgaddress{\street{Lot 660, Hay Moulay Rachid}, \city{Ben Guerir}, \postcode{43150}, \country{Morocco}}}

%\affil[2]{\orgdiv{Department}, \orgname{Organization}, \orgaddress{\street{Street}, \city{City}, \postcode{10587}, \state{State}, \country{Country}}}
%\affil[3]{\orgdiv{Department}, \orgname{Organization}, \orgaddress{\street{Street}, \city{City}, \postcode{610101}, \state{State}, \country{Country}}}


\abstract{
This paper proposes two iterative outer-approximation algorithms for semidefinite programs (SDPs) based on block factor-width-two matrices.
The first method uses small positive semidefinite (PSD) blocks and updates the approximation through eigenvector-based block replacement
while keeping the number of PSD blocks fixed. Building on this framework, a hybrid method keeps a controlled subset of the initial blocks
and adds linear inequalities to reduce subproblem cost. Experiments on sparse and dense SDPs show that the hybrid method often attains objective
bounds comparable to those of the first method in considerably less time and can substantially reduce memory use during the hybrid iterations.
}

\keywords{Semidefinite programming, Outer approximation algorithms, Block factor-width-two matrices}
%%================================%%
%% Sample for structured abstract %%
%%================================%%

\maketitle

%==========================================================================================================================================

\section{Introduction}\label{sec1}

Semidefinite programming (SDP) is a powerful and fundamental class of convex optimization problems that has garnered significant attention
across many scientific and engineering disciplines~\cite{vandenberghe1996semidefinite, boyd1994linear, lanckriet2004learning, bisbos2007second}.
As an extension of linear programming (LP) and second-order cone programming (SOCP)~\cite{alizadeh2003second, boyd2004convex}, SDP generalizes
these standard optimization frameworks to the set of symmetric matrices, allowing for the modeling of more complex problems. In addition,
semidefinite programs (SDPs) serve as effective relaxation techniques, providing valuable bounds on the optimal cost for a wide range of problems,
such as combinatorial optimization~\cite{goemans1995improved, sotirov2012sdp}, graph partitioning~\cite{karisch1998semidefinite}, and non-convex
quadratic integer optimization~\cite{buchheim2013semidefinite}.

Interior-point methods (IPMs) are widely used to solve SDPs to high accuracy~\cite{mehrotra1992implementation,wright1997primal} and form the basis
of solvers such as MOSEK~\cite{aps2019mosek}, SDPA~\cite{yamashita2003implementation}, and SeDuMi~\cite{sturm1999using}. For large problems,
however, the memory requirements and the cost of the linear systems solved at each iteration can become limiting. This has motivated preprocessing
techniques~\cite{kungurtsev2020two,cheung2013preprocessing,waki2013facial} and methods that exploit matrix
sparsity~\cite{fujisawa1997exploiting,vandenberghe2015chordal}. First-order and structured
methods~\cite{wen2010alternating,tu2014practical,odonoghue2016conic,yang2015sdpnal,helmberg2000spectral,ding2023revisiting,yurtsever2021scalable}
and methods based on low-rank factorizations~\cite{burer2005local,burer2003nonlinear,monteiro2026lowrank} offer other ways to reduce the per-iteration
cost, with overall performance depending on the problem structure and required accuracy. GPU implementations have been developed for first-order
methods, including low-rank SDP algorithms~\cite{han2024accelerating,lu2025overview}, and for IPMs in conic
optimization~\cite{chen2024cuclarabel,barratt2026moreau,essousy2026gpu}. In linear programming, GPU acceleration has also been combined with
matrix-free IPMs, which use matrix--vector products to avoid assembling the Newton systems~\cite{smith2012gpu}.

A complementary approach is to simplify the SDP formulation by replacing the positive semidefinite (PSD) cone with a more tractable approximation.
Diagonally dominant (DD) matrices~\cite{barker1975cones} and scaled diagonally dominant (SDD) matrices~\cite{boman2005factor} define inner cones
that lead to LPs and SOCPs, respectively~\cite{ahmadi2014dsos}. The SDD cone coincides with the cone of factor-width-two matrices, while block
factor-width-two cones allow larger PSD blocks~\cite{sootla2019block,zheng2022block}. Varying the block partition offers a way to balance
approximation quality and computational cost. These cones and their duals provide inner and outer approximations of the PSD cone, respectively,
but a fixed approximation can still produce conservative bounds.

Iterative schemes address this conservatism by adapting the approximation across successive solves. Cutting-plane
methods~\cite{dantzig1959linear,gomory2009outline} tighten relaxations by adding valid linear
inequalities~\cite{konno2002cutting,krishnan2006semidefinite}. Ahmadi et al.~\cite{ahmadi2017optimization} use eigenvectors in a column-generation
scheme for DD and SDD approximations; in the dual view, this adds linear or second-order cone cuts. Wang et al.~\cite{wang2021polyhedral} developed
sparse polyhedral approximations based on expanded semidefinite bases and used them to initialize an eigenvector cutting-plane scheme. An alternative
to cut accumulation is to update the basis of the approximating cone. Ahmadi and Hall~\cite{ahmadi2017sum} introduced such updates for DD and SDD
approximations using Cholesky factors, and Liao and Zheng~\cite{liao2022iterative} extended the approach to block factor-width-two cones. Roig-Solvas
and Sznaier~\cite{roig2022globally} developed a two-phase LP/SOCP scheme based on basis updates to obtain $\epsilon$-optimal solutions under their
assumptions. Structured cone approximations also appear in the partial facial-reduction method of Permenter and Parrilo~\cite{permenter2018partial}.

Accumulating cuts can enlarge later subproblems, while global basis updates can make initially sparse coefficient blocks dense. We therefore
develop two outer-approximation algorithms based on the duals of block factor-width-two cones. The first algorithm replaces one PSD block at a
time using eigenvectors of the current slack, keeping the number and orders of the blocks fixed. The main computational development is the hybrid
algorithm, which keeps a controlled subset of the initial blocks and adds an eigenvector block together with polyhedral constraints.
It then updates one PSD block at a time, keeping the number and orders fixed after the first hybrid step. Our analysis identifies sufficient
inactivity conditions for bound monotonicity and provides spectral objective-error estimates and a conditional convergence criterion. Numerical
experiments on sparse and dense SDPs examine the resulting trade-offs between bound quality, runtime, and memory, while a structural limit-analysis
application illustrates the replacement framework with many small PSD cones.

The remainder of the paper is organized as follows. Section~\ref{sec2} reviews PSD cone approximations and their inner and outer SDP formulations.
Section~\ref{sec3} presents the algorithms, their supporting analysis, and illustrative examples. Section~\ref{sec4} reports the numerical experiments,
and Section~\ref{sec5} concludes the paper.

%==========================================================================================================================================

\section{Background on PSD Cone Approximations}\label{sec2}

SDPs are convex optimization problems that consist of minimizing a linear objective under linear constraints over the set of PSD matrices.
The standard forms of the primal and dual problems are written as
\begin{subequations} \label{sdp}
	\begin{equation}
		\label{sdp_p}
		\begin{aligned}
			p^\star := \min_{X} \quad & \langle C , X \rangle                                 \\
			\text{s.t.} \quad         & \langle A_i , X \rangle = b_i, \quad i = 1, \dots, m, \\
			                          & X \in\mathbb{S}^n_+,
		\end{aligned}
	\end{equation}
	\begin{equation}
		\label{sdp_d}
		\begin{aligned}
			d^\star := \max_{S, y} \quad & b^\top y                      \\
			\text{s.t.} \quad            & S + \sum_{i=1}^m y_i A_i = C, \\
			                             & S \in\mathbb{S}^n_+,
		\end{aligned}
	\end{equation}
\end{subequations}
where $C$ and $A_1,\dots,A_m\in\mathbb{S}^n$ and $b\in\mathbb{R}^m$. Here, $\mathbb{S}^n$ denotes the space of real symmetric $n\times n$ matrices,
and $\mathbb{S}^n_+\subseteq\mathbb{S}^n$ is the cone of symmetric PSD matrices. The notation $\langle\cdot,\cdot \rangle$ denotes the standard
Frobenius inner product on $\mathbb{S}^n$, defined by $\langle A , B \rangle = \operatorname{tr}(AB)$. We assume that the original primal and dual
SDPs~\eqref{sdp} attain finite optimal values and that strong duality holds, i.e., $p^\star=d^\star$.

We introduce a set of widely used approximation cones that can be used in place of the PSD cone to simplify SDPs. These cones possess structural
properties that enable the reformulation of SDPs into more tractable problems, thereby facilitating efficient computation of approximate solutions.

\subsection{Polyhedral Approximations}

Polyhedral cones are among the simplest convex approximations of the PSD cone. Their representation using finitely many scalar linear
inequalities leads to linear programming formulations of the corresponding SDP approximations.

A basic polyhedral family is the set of {\it nonnegative diagonal matrices} $\mathcal{D}_n$:
\begin{equation*}
	\mathcal{D}_n = \Bigl\{ X\in\mathbb{S}^n\;:\; X_{ii} \geq 0,\; X_{ij} = 0\; \forall i\neq j \Bigr\}.
\end{equation*}
Its dual cone, denoted $\mathcal{D}_n^\star$, is the set of symmetric matrices with nonnegative diagonal entries:
\begin{equation*}
	\mathcal{D}_n^\star = \Bigl\{ X\in\mathbb{S}^n\;:\; X_{ii} \geq 0\Bigr\}.
\end{equation*}
Both cones can be represented using the following linear characterization:
\begin{equation*}
	\mathcal{D}_n = \Bigl\{\sum_{i=1}^n \mu_i e_i e_i^\top \;:\; \mu_i\geq 0\Bigr\},
\end{equation*}
and
\begin{equation*}
	\mathcal{D}_n^\star = \Bigl\{X\in\mathbb{S}^n\;:\; e_i^\top Xe_i\geq 0,\; i=1,\dots,n \Bigr\},
\end{equation*}
where $\{e_i\}_{i=1}^n$ are the standard unit vectors of $\mathbb{R}^n$: $(1,0,\dots,0)^\top, (0,1,\dots,0)^\top,\dots, (0,0,\dots,1)^\top$.

Another polyhedral set is the cone of symmetric {\it diagonally dominant matrices} \cite{barker1975cones}, denoted \(\mathcal{DD}_n\) and defined as
\begin{equation*}
	\mathcal{DD}_n = \Bigl\{ X\in\mathbb{S}^n\;:\;X_{ii}\geq\sum_{j\neq i}|X_{ij}|\Bigr\}.
\end{equation*}

Equivalently, \(\mathcal{DD}_n\) is the convex cone generated by its extreme rays and can be written as
\begin{equation*}
	\mathcal{DD}_n = \Bigl\{\sum_{i=1}^{n^2} \mu_i v_iv_i^\top \;:\; \mu_i\geq 0\Bigr\},
\end{equation*}
and its dual cone is given by
\begin{equation*}
	\mathcal{DD}_n^\star = \Bigl\{X\in\mathbb{S}^n\;:\; v_i^\top Xv_i\geq 0,\; i=1,\dots,n^2 \Bigr\}.
\end{equation*}
Here $\{v_i\}_{i=1}^{n^2}$ enumerates the vectors $e_i$, $1\leq i\leq n$, and $e_i+e_j$ and $e_i-e_j$, $1\leq i<j\leq n$.

It is easy to see that the following inclusion holds:
\begin{equation}\label{inclus1}
	\mathcal{D}_n \subseteq \mathcal{DD}_n \subseteq \mathbb{S}_+^n \subseteq \mathcal{DD}_n^\star \subseteq \mathcal{D}_n^\star.
\end{equation}
These generating representations use $n$ nonnegative coefficients for $\mathcal D_n$ and $n^2$ for $\mathcal{DD}_n$. The latter cone gives a tighter
inner approximation of $\mathbb S_+^n$; correspondingly, $\mathcal{DD}_n^\star$ gives a tighter outer approximation than $\mathcal D_n^\star$.

\subsection{Second-Order Cone Approximation}

A tighter approximation of the PSD cone, obtained by generalizing \(\mathcal{DD}_n\), is the cone of \emph{scaled diagonally dominant matrices}
\(\mathcal{SDD}_n\), defined as follows \cite{boman2005factor}:
\begin{equation*}
	\mathcal{SDD}_n = \Bigl\{ DAD\;:\;A\in \mathcal{DD}_n,\;D\in\mathcal{D}_n,\; D_{ii}>0\Bigr\}.
\end{equation*}
This set can be equivalently expressed in terms of $2\times2$ PSD matrices as follows
\begin{equation*}
	\mathcal{SDD}_n = \Biggl\{ \sum_{i=1}^{\binom n2} E_i^\top X_iE_i\;:\;X_i\in\mathbb{S}^2_+\Biggr\},
\end{equation*}
where the rectangular matrices $E_i$ are formed by the combination of $n$ standard basis vectors taken 2 without repetition. In other words,
each matrix \(E_i \in \mathbb{R}^{2 \times n}\) selects a pair of rows corresponding to two distinct standard basis vectors of \(\mathbb{R}^n\).
For example, the selector matrices for \(\mathcal{SDD}_3\) are:
\[
	E_1=\begin{pmatrix}
		1 & 0 & 0 \\
		0 & 1 & 0
	\end{pmatrix},\; E_2=\begin{pmatrix}
		1 & 0 & 0 \\
		0 & 0 & 1
	\end{pmatrix},\; E_3=\begin{pmatrix}
		0 & 1 & 0 \\
		0 & 0 & 1
	\end{pmatrix}.
\]
It follows that $\mathcal{SDD}_n$ can be represented using second-order cones, as $\mathbb{S}_+^2$ can be written as follows:
\begin{equation*}
	X=\begin{bmatrix}
		\;x_1 & x_2\; \\
		\;x_2 & x_3\;
	\end{bmatrix}\in \mathbb{S}_+^2 \Longleftrightarrow  x_1 + x_3 \geq \sqrt{(x_1-x_3)^2 + (2x_2)^2}.
\end{equation*}
Moreover, the following inclusion \cite{boman2005factor} holds:
\begin{equation}
	\label{inclusion}
	\mathcal{DD}_n\subseteq \mathcal{SDD}_n\subseteq\mathbb{S}^n_+\subseteq \mathcal{SDD}_n^\star\subseteq \mathcal{DD}_n^\star,
\end{equation}
where $\mathcal{SDD}_n^\star$ is the dual cone of $\mathcal{SDD}_n$ given by
\begin{equation*}
	\mathcal{SDD}_n^\star = \Bigl\{ X\in\mathbb{S}^n:E_iXE_i^\top\in\mathbb{S}_+^2,\, i=1,\dots,{\binom n2}\Bigr\}.
\end{equation*}

\subsection{Block Factor-Width-Two Approximation}

The preceding inner and outer approximations admit formulations with linear or second-order cone constraints. Although computationally
efficient, these approximations can be conservative. Block factor-width-two matrices extend these constructions by allowing larger PSD
blocks~\cite{sootla2019block,zheng2022block}.

We recall the following definitions from~\cite{sootla2019block}. Let \(X\in\mathbb{S}^n\), and let \(\alpha=\{\alpha_1,\alpha_2,\dots,\alpha_p\}\)
be a sequence of positive integers satisfying \(2\leq p\leq n\) and \(\sum_{i=1}^p\alpha_i=n\).
\begin{definition}
	We say that $\alpha$ is a partition of the matrix $X$, or the matrix $X$ is partitioned by $\alpha$ if $X$ can be written as:
	\[
		X =
		\begin{bmatrix}
			X_{11} & \cdots & X_{1p} \\
			\vdots & \ddots & \vdots \\
			X_{p1} & \cdots & X_{pp}
		\end{bmatrix},
	\]
	where $X_{ij}\in\mathbb{R}^{\alpha_i\times\alpha_j},\; \forall i, j=1,2,\dots,p$.

\end{definition}

\begin{definition}

	A partition $\alpha$ is said to be finer than another partition $\beta$, denoted $\alpha \sqsubseteq \beta$, if $\alpha$ can be obtained by
	subdividing one or more blocks of $\beta$. In other words, every block in $\alpha$ is fully contained within some block of $\beta$.

\end{definition}

\begin{definition}\label{def:fw2}

	For the fixed partition $\alpha$, a matrix $X\in\mathbb{S}^n$ is a block factor-width-two matrix if there exist matrices $Z_{ij}$ such that
	\begin{equation*}
		X = \sum_{1\leq i<j \leq p}{E^{\alpha\top}_{ij}}Z_{ij}E^\alpha_{ij},
	\end{equation*}
	with $Z_{ij}\in\mathbb{S}^{\alpha_i+\alpha_j}_+$ and $E_{ij}^\alpha = \begin{bmatrix}
			E_i^\alpha \\ E_j^\alpha\end{bmatrix}\in\mathbb{R}^{(\alpha_i+\alpha_j)\times n}$ where $E_i^\alpha = \begin{bmatrix}
			0 & 0 & \cdots & I_{\alpha_i} & \cdots & 0 \end{bmatrix}.$
\end{definition}

The set of block factor-width-two matrices is denoted by  $\mathcal{FW}_{\alpha,2}^n$, and its dual cone is denoted by
$({\mathcal{FW}_{\alpha,2}^n})^\star$ which can be expressed as:
\begin{equation*}
	{(\mathcal{FW}_{\alpha,2}^n)}^\star =\Bigl\{ X\in\mathbb{S}^n:{E_{ij}^\alpha}XE_{ij}^{\alpha\top}\succeq0,\; 1\leq i<j\leq p \Bigr\}.
\end{equation*}
It can be easily noticed that $\mathcal{FW}_{\alpha,2}^n = \mathcal{SDD}_n$ and $\mathcal{FW}_{\beta,2}^n=\mathbb{S}^n_+$ for the trivial
partitions $\alpha = \{1,1,\dots, 1\}$ and $\beta=\{\beta_1,\beta_2\}$ such that $\beta_1+\beta_2=n$. Moreover, for a partition $\gamma$ such
that $\alpha\sqsubseteq\gamma\sqsubseteq\beta$ the inclusion \eqref{inclusion} can be extended to \cite{sootla2019block}:
\begin{align}
	\label{inclusion2}
	\mathcal{SDD}_n = \mathcal{FW}_{\alpha,2}^n\subseteq\mathcal{FW}_{\gamma,2}^n\subseteq\mathcal{FW}_{\beta,2}^n=\mathbb{S}^n_+
	= {{(\mathcal{FW}_{\beta,2}^n})}^\star\subseteq {{(\mathcal{FW}_{\gamma,2}^n})}^\star\subseteq {{(\mathcal{FW}_{\alpha,2}^n})}^\star=
	\mathcal{SDD}_n^\star.
\end{align}
Formally, the block representation in Definition~\ref{def:fw2} shares the structure of the clique decomposition used in sparse semidefinite
programming, which gives an exact representation of PSD matrices with the specified chordal sparsity pattern when the index subsets are its maximal
cliques~\cite{vandenberghe2015chordal,zheng2021chordal}. In particular, a two-block partition $\beta=\{\beta_1,\beta_2\}$ yields a single pair
covering $\{1,\dots,n\}$, explaining why $\mathcal{FW}_{\beta,2}^n=\mathbb{S}_+^n$ in~\eqref{inclusion2}, whereas a finer partition imposes a fixed
block structure regardless of data sparsity and therefore yields an approximation.

The cones $\mathcal D_n$ and $\mathcal{DD}_n$ provide computationally inexpensive inner approximations of the PSD cone, while their dual
cones provide polyhedral outer approximations. Membership in $\mathcal D_n^\star$ and $\mathcal{DD}_n^\star$ is expressed by $n$ and $n^2$ scalar
linear inequalities, respectively. Membership in ${(\mathcal{FW}_{\alpha,2}^n)}^\star$ instead requires $\binom{p}{2}$ PSD constraints of orders
$\alpha_i+\alpha_j$, $1\leq i<j\leq p$. The inclusions~\eqref{inclus1}--\eqref{inclusion2} show that these PSD blocks give a tighter outer
approximation than the polyhedral cones, with computational cost depending on both their number and their orders.

\subsection{Inner and Outer Approximation of SDPs}

The core idea behind approximating SDPs is to replace the PSD constraint with a computationally more tractable alternative. This can be achieved by
either providing an {\it outer approximation} (relaxing the PSD constraint) or an {\it inner approximation} (imposing a stronger condition instead
of $X\in\mathbb{S}^n_+$) of the original problem \eqref{sdp}. Furthermore, one may choose to approximate either the primal or the dual formulation
of the original SDP \eqref{sdp}, depending on the intended application and computational considerations.

To construct an inner approximation of the SDP \eqref{sdp}, one can operate on the primal formulation \eqref{sdp_p} by replacing the PSD constraint
with a stricter yet more tractable condition, such as $X\in\mathcal{D}_n,\;\mathcal{DD}_n,$ or $\mathcal{FW}_{\alpha,2}^n$. For example, an inner
approximation of \eqref{sdp_p} using $\mathcal{FW}_{\alpha,2}^n$ with $\alpha = \{ \alpha_1, \alpha_2, \dots,\alpha_p \}$ reads as
\begin{equation*}
	\begin{aligned}
		p_{\mathrm{in}}:=\min_{X}\quad  & \langle C , X \rangle \\
		\text { s.t. }\quad & \langle A_i , X \rangle = b_i,\;\;i=1,\dots, m, \\
		                    & X\in \mathcal{FW}_{\alpha,2}^n,
	\end{aligned}
\end{equation*}
which can be explicitly written as
\begin{equation}
	\label{inner2}
	\begin{aligned}
		p_{\mathrm{in}}:=\min_{X_{ij}}\quad & \sum_{1\leq i<j\leq p}\langle  E_{ij}^\alpha C {E_{ij}^\alpha}^\top , X_{ij} \rangle                         \\
		\text { s.t. }\quad     & \sum_{1\leq i<j\leq p} \langle E_{ij}^\alpha A_k {E_{ij}^\alpha}^\top , X_{ij} \rangle = b_k,\;k=1,\dots,m, \\
		                        & X_{ij}\in\mathbb{S}^{\alpha_i+\alpha_j}_+, \;\;\;1\leq i<j\leq p,
	\end{aligned}
\end{equation}
with
\begin{align*}
	X = \sum_{1\leq i<j\leq p}{E_{ij}^\alpha}^\top X_{ij}E_{ij}^\alpha.
\end{align*}
Every feasible solution of~\eqref{inner2} yields a primal-feasible matrix for~\eqref{sdp_p}. Whenever the inner approximation is feasible, its
optimal value therefore satisfies
\begin{align*}
	p^\star\leq p_{\mathrm{in}}.
\end{align*}
Similarly, an outer approximation of the SDP \eqref{sdp_p} can be obtained by replacing the PSD cone with the dual cones defined in the previous
subsections. For instance, substituting $\mathbb{S}_+^n$ with ${(\mathcal{FW}_{\alpha,2}^n)}^\star$ yields the relaxed problem:
\begin{equation}
	\label{outer_dual}
	\begin{aligned}
		p_{\mathrm{out}}:=\min_{X}\quad  & \langle C , X \rangle  \\
		\text { s.t. }\quad & \langle A_i , X \rangle = b_i,\;\;i=1,\dots, m, \\
		                    & X\in {(\mathcal{FW}_{\alpha,2}^n)}^\star,
	\end{aligned}
\end{equation}
which gives a lower bound for the optimal cost of \eqref{sdp_p}, i.e.,
\begin{align*}
	p_{\mathrm{out}}\leq p^\star.
\end{align*}
The problem \eqref{outer_dual} can be equivalently written as
\begin{equation}
	\label{outer}
	\begin{aligned}
		p_{\mathrm{out}}:=\min_{X}\quad  & \langle C , X \rangle \\
		\text { s.t. }\quad & \langle A_k , X \rangle = b_k,\;\;k=1,\dots, m, \\
		                    & E_{ij}^\alpha X{E_{ij}^\alpha}^\top\in\mathbb{S}^{\alpha_i+\alpha_j}_+ , \;\;1\leq i<j\leq p.
	\end{aligned}
\end{equation}

Every feasible solution of~\eqref{outer} satisfies the primal equality constraints, but may fail to be PSD. The standing assumptions guarantee
feasibility of this outer relaxation, but its objective may be unbounded below. The inner approximation need not be feasible; whenever it is feasible,
its optimal value is finite because its objective is bounded below by $p^\star$. A finite optimal value need not be attained for semidefinite
approximations.

\begin{figure*}[t]
	\centering
	\begin{subfigure}[t]{0.49\textwidth}
		\centering
		\includegraphics[width=\textwidth]{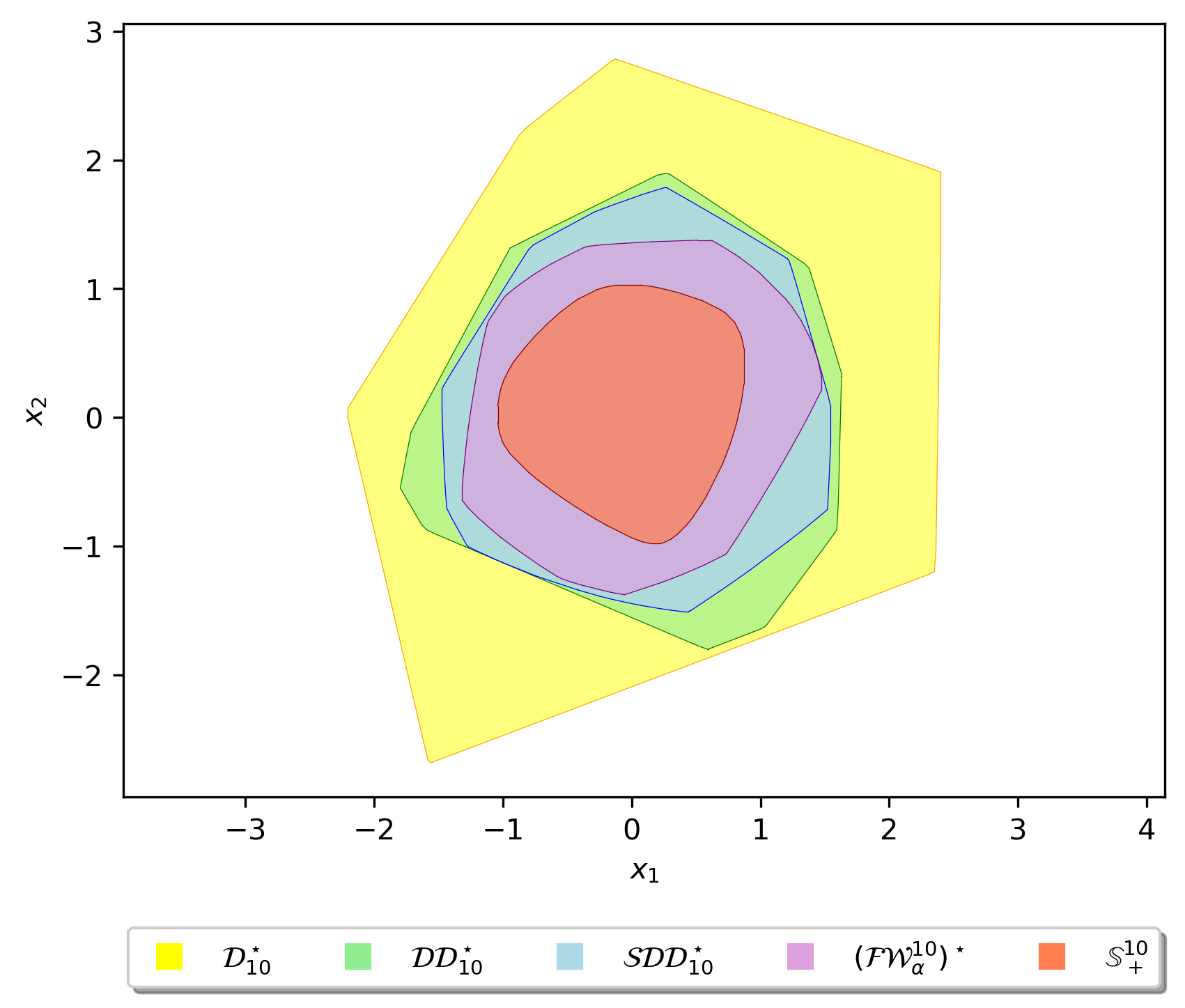}
		\caption{}
		\label{outer_sets}
	\end{subfigure}
	\hfill
	\begin{subfigure}[t]{0.49\textwidth}
		\centering
		\includegraphics[width=\textwidth]{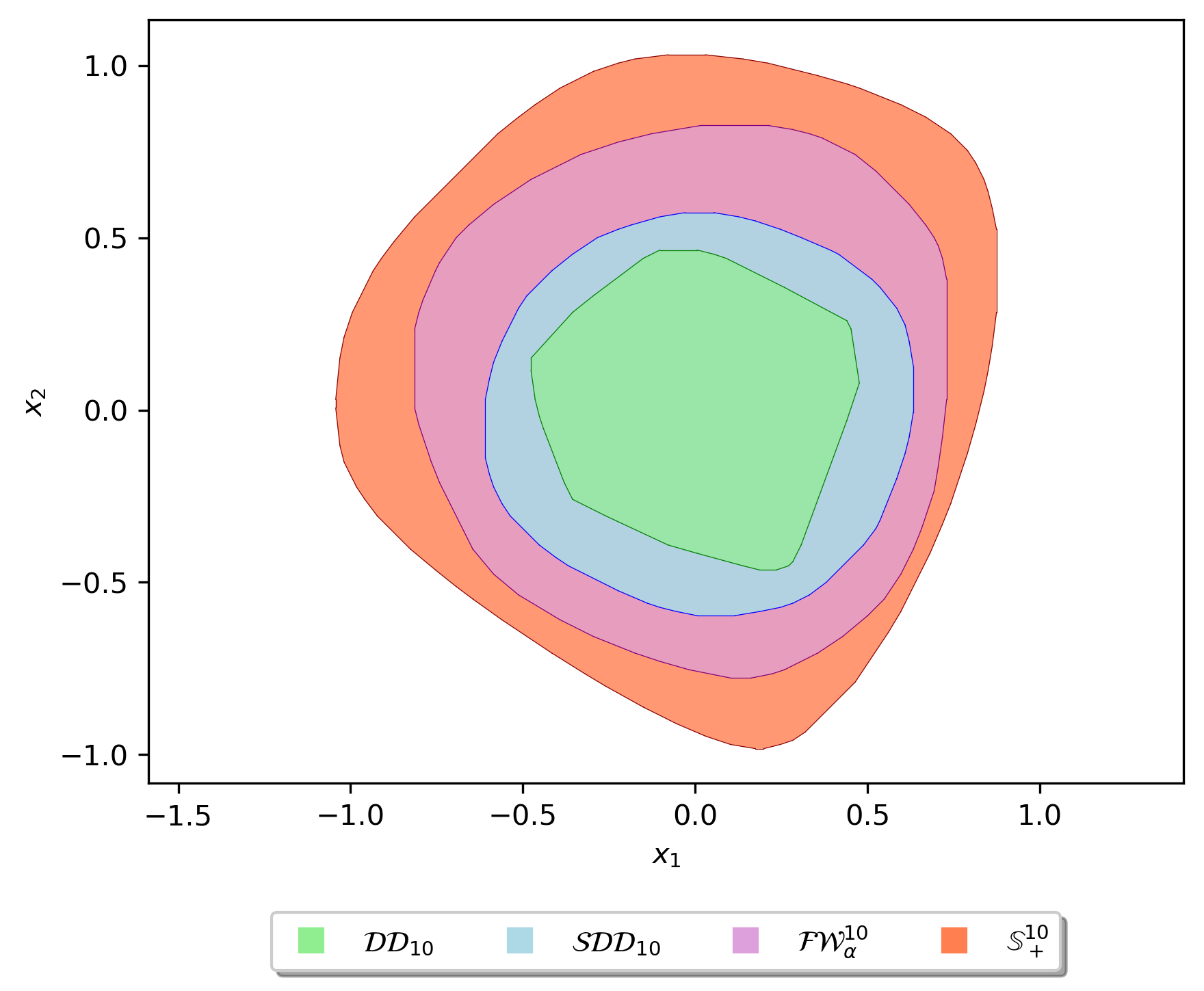}
		\caption{}
		\label{inner_sets}
	\end{subfigure}
	\caption{Approximations of the PSD set \(\{(x_1,x_2):\, I_{10} + x_1 A + x_2 B\in \mathbb{S}^{10}_+\}\): (a) outer approximations with
	\(\mathcal{D}_{10}^\star\), \(\mathcal{DD}_{10}^\star\), \(\mathcal{SDD}_{10}^\star\), and \({(\mathcal{FW}_{\alpha,2}^{10})}^\star\);
	(b) inner approximations via \(\mathcal{DD}_{10}\), \(\mathcal{SDD}_{10}\), and \(\mathcal{FW}_{\alpha,2}^{10}\).}
	\label{example1}
\end{figure*}

To illustrate outer and inner approximations of the PSD cone, we examine the feasible sets of parameters \((x_1,x_2)\) for which the symmetric
matrix \(I_{10} + x_1A + x_2B\) lies within various structured cones, where \(A\) and \(B\) are randomly generated symmetric \(10 \times 10\)
matrices. Figure~\ref{outer_sets} depicts the feasible regions obtained via outer approximations employing the cones \(\mathcal{D}_{10}^\star\),
\(\mathcal{DD}_{10}^\star\), \(\mathcal{SDD}_{10}^\star\), and \({(\mathcal{FW}_{\alpha,2}^{10})}^\star\) with partition \(\alpha = \{2,2,2,2,2\}\),
alongside the reference cone \(\mathbb{S}^{10}_+\). Figure~\ref{inner_sets} presents analogous feasible sets arising from inner approximations based
on the inner cones \(\mathcal{DD}_{10}\), \(\mathcal{SDD}_{10}\), and \(\mathcal{FW}_{\alpha,2}^{10}\), again including \(\mathbb{S}^{10}_+\).
The diagonal approximation is omitted from Figure~\ref{inner_sets}, since for generic $A$ and $B$ its feasible parameter set reduces to the singleton
$\{(0,0)\}$. Both subfigures provide visual confirmation of the theoretical inclusion relationships given in \eqref{inclus1}--\eqref{inclusion2}.

%==========================================================================================================================================

\section{Iterative Sequence of Outer Approximations}\label{sec3}

In this section, we present two iterative outer-approximation algorithms that start from the same structured outer approximation of the dual
SDP~\eqref{sdp_d}. The coordinate selectors \(E_{ij}^\alpha\) initialize the transformation matrices \(U_k^0\), and later subproblems use
matrices \(U_k^t\) updated from the preceding slack. The first algorithm keeps the number and orders of its PSD blocks fixed throughout,
whereas the hybrid algorithm forms a new set of PSD blocks at its first hybrid step and keeps their number and orders fixed thereafter.

Given a partition \(\alpha=\{\alpha_1, \alpha_2,\dots,\alpha_p\}\), for the initial relaxation we enumerate the \(\binom{p}{2}\)
pairs \(1\leq i<j\leq p\) by \(k\) and write \(U_k=U_k^0=E_{ij}^\alpha\in\mathbb R^{r_k\times n}\), where \(r_k=\alpha_i+\alpha_j\). We write
the corresponding slack constraints at iteration \(t\) as \(U_k^t S(U_k^t)^\top\succeq0\). In what follows, we write
\(\mathcal{FW}_\alpha^n\) for \(\mathcal{FW}_{\alpha,2}^n\).

\subsection{Iterative Block-Replacement Scheme}

The initial outer approximation of the dual problem~\eqref{sdp_d} using ${(\mathcal{FW}_{\alpha}^n)}^\star$ is given by:
\begin{equation*}
	\begin{aligned}
		\max_{y, S}\quad & b^\top y   \\
		\text { s.t. }\quad & S + \sum_{i=1}^m y_i A_i = C  \\
		                    & U_kS{U_k^{\top}}\in\mathbb{S}^{r_k}_+, \;\;k=1,\dots, {\binom p2},
	\end{aligned}
\end{equation*}
which can be equivalently written as
\begin{equation}
	\label{outer_1}
	\begin{aligned}
		\max_{y} \quad    & b^\top y   \\
		\text{s.t.} \quad & {U_k}C{U_k^\top} - \sum_{i=1}^m y_i {U_k}A_i{U_k^\top}\in\mathbb{S}^{r_k}_+,\;\;k=1,\dots,\binom{p}{2}.
	\end{aligned}
\end{equation}
It is not difficult to see that the outer approximation \eqref{outer_1} yields an upper bound on the SDP cost $d^\star=p^\star$, as it maximizes
the dual objective over an enlarged feasible region. However, we can get lower bounds on \(-d^\star\) by flipping the sign of the objective value
to get the following minimization problem:
\begin{equation}
	\label{outer_2}
	\begin{aligned}
		L_0 = \min_{y} \quad & -b^\top y  \\
		\text{s.t.} \quad    & {U_k}C{U_k^\top} - \sum_{i=1}^m y_i {U_k}A_i{U_k^\top}\in\mathbb{S}^{r_k}_+,\;\;k=1,\dots,\binom{p}{2}.
	\end{aligned}
\end{equation}
Thus $L_0\leq-d^\star$. If the minimum is attained at $y^{0,\star}$, then $L_0=-b^\top y^{0,\star}$.

At iteration \(t\geq0\), the outer approximation takes the form
\begin{equation}
	\label{outer_3}
	\begin{aligned}
		L_t := \min_{y,S}\quad & -b^\top y \\
		\text{s.t.}\quad & S+\sum_{i=1}^m y_i A_i=C, \\
		                 & U_k^t S(U_k^t)^\top\in\mathbb{S}^{r_k}_+,\quad k=1,\dots,\binom{p}{2}.
	\end{aligned}
\end{equation}
Substituting \(S=C-\sum_{i=1}^m y_i A_i\) eliminates the full slack matrix and its \(n(n+1)/2\) scalar equality constraints. The resulting PSD
constraints are \(\bar C_k^t-\sum_{i=1}^m y_i\bar A_{i,k}^t\succeq0\) for all \(k\), where \(\bar C_k^t=U_k^t C(U_k^t)^\top\) and
\(\bar A_{i,k}^t=U_k^t A_i(U_k^t)^\top\).

At a slack \(S\) feasible for the current relaxation, a PSD block is \emph{inactive} if \(U_k^t S (U_k^t)^\top\succ0\), equivalently if its smallest
eigenvalue is positive, and \emph{active} if its smallest eigenvalue is zero. The update rules in this section apply whenever the current
relaxation has a finite, attained optimum. Starting from \(L_0\) in~\eqref{outer_2} with \(U_k^0=U_k\), at each iteration \(t\geq 1\) exactly
one matrix \(U_{k_t}^t\) is updated, where
\begin{equation}\label{index}
	k_t \in \arg\max_{k=1,\dots,\binom{p}{2}}\lambda_{\min}\left(\bar{C}_k^{t-1}-\sum_{i=1}^{m}y_i^{t-1,\star}\bar{A}_{i,k}^{t-1}\right)
\end{equation}
is the index of a block with largest minimum eigenvalue. In a tie, select the block whose original coordinate pair \((i,j)\) comes first in
lexicographic order. The rows of \(U_{k_t}^t\in\mathbb{R}^{r_{k_t}\times n}\) are the orthonormal eigenvectors associated with the \(r_{k_t}\)
smallest eigenvalues of the slack \(S_{t-1}^\star\) in the optimal pair \((y^{t-1,\star},S_{t-1}^\star)\) of the previous subproblem. All other
constraints remain unchanged.

Let \(S=S_{t-1}^\star\) and \(r=r_{k_t}\). When \(\lambda_{\min}(S)<0\), the new block excludes the current optimizer because
\(U_{k_t}^t S(U_{k_t}^t)^\top\) retains this negative eigenvalue. By Cauchy interlacing, for every \(U\in\mathbb R^{r\times n}\) with
\(UU^\top=I_r\), the \(i\)-th smallest eigenvalue of \(USU^\top\) is at least the \(i\)-th smallest eigenvalue of \(S\). Taking
\(U=U_{k_t}^t\) attains all these lower bounds and hence maximizes \(\operatorname{dist}_F(USU^\top,\mathbb S_+^r)\) over such matrices,
where \(\operatorname{dist}_F(USU^\top,\mathbb S_+^r)^2\) is the sum of the squares of the negative eigenvalues of \(USU^\top\).
Algorithm~\ref{algo} summarizes this iterative outer-approximation scheme.

The resulting relaxations satisfy the following validity property.
\begin{proposition}[Validity of the outer relaxations]
	\label{prop:outer-validity}
	Under the assumptions of Section~\ref{sec2}, every subproblem~\eqref{outer_3} is feasible and its optimal value satisfies $L_t\leq -d^\star$.
	If an optimal pair $(y^{t,\star},S_t^\star)$ of~\eqref{outer_3} satisfies $S_t^\star\succeq0$, then $(y^{t,\star},S_t^\star)$ is optimal for
	the dual SDP~\eqref{sdp_d} and $L_t=-d^\star$.
\end{proposition}

\begin{proof}
	Every feasible point $(y,S)$ of \eqref{sdp_d} satisfies $U_k^t S(U_k^t)^\top\succeq 0$ for each $k$. Thus \eqref{outer_3} is feasible and
	$L_t\leq -d^\star$. If an optimal pair $(y^{t,\star},S_t^\star)$ satisfies $S_t^\star\succeq0$, dual feasibility gives
	$L_t=-b^\top y^{t,\star}\geq -d^\star$. Equality follows, so $(y^{t,\star},S_t^\star)$ is optimal for \eqref{sdp_d}.
\end{proof}

By Proposition~\ref{prop:outer-validity}, the subproblems~\eqref{outer_3} are feasible. Feasibility of the corresponding conic dual provides a
finite lower bound by weak duality. At $t=0$, this condition is equivalent to the existence of a primal-feasible matrix $X_0\in\mathcal{FW}_\alpha^n$.
For any such matrix, \(-\langle C,X_0\rangle\leq L_0\leq-d^\star,\) so the initial relaxation has a finite value.

A closely related approach by Ahmadi et al.~\cite{ahmadi2017optimization} constructs an iterative outer approximation starting from
\(\mathcal{DD}_n^\star\) or \(\mathcal{SDD}_n^\star\) and accumulating scalar or order-two eigenvector constraints, which yields nested
feasible sets and nondecreasing lower bounds. Adding eigenvector PSD blocks to~\eqref{outer_3}, while retaining all previous constraints,
gives a higher-order analogue of their dual cutting-plane scheme for block factor-width-two relaxations. By contrast, Algorithm~\ref{algo}
replaces one PSD block at a time to keep the number and orders of the blocks fixed; Theorem~\ref{thm:replacement-monotonicity} below shows
that this replacement still preserves monotonicity whenever the replaced block is inactive.

A second related strategy is the iterative basis update introduced by Ahmadi and Hall~\cite{ahmadi2017sum} and extended to block
factor-width-two cones by Liao and Zheng~\cite{liao2022iterative}. Because an optimizer of the primal outer relaxation may be indefinite,
their outer scheme updates the basis from the dual slack, restricting it to a basis-transformed block factor-width-two cone so that it
remains positive semidefinite and keeps the preceding dual iterate feasible, yielding nondecreasing lower bounds on \(p^\star\). Unlike the
reduced form of \eqref{outer_3} after eliminating $S$, however, this formulation retains a symmetric matrix equality equivalent to \(n(n+1)/2\)
scalar equalities, which can make it more expensive than their inner approximation.

\begin{algorithm}[t]
	\caption{\enskip Iterative outer approximation scheme}
	\label{algo}
	\begin{algorithmic}[1]
		\Require \(b\in\mathbb{R}^m,\; C,\, A_i \in \mathbb{S}^n \), number of solves \(t_{\max}\geq1\) and a partition $\alpha$
		\Ensure Last computed lower bound on \(-d^\star\) and corresponding relaxation optimizer
		\State Initialize \( \{U_k^0\} \)  with  \( \{E_{ij}^\alpha\}\)
		\State Solve \eqref{outer_2} to obtain \((y^{0,\star},S_0^\star)\) and \(L_0\)
		\For {\(t=1,\dots,t_{\max}-1\)}
			\State Find \(k_t\) using \eqref{index}
			\State Set the rows of \(U_{k_t}^{t}\) to the orthonormal eigenvectors for the \(r_{k_t}\) smallest eigenvalues of \(S_{t-1}^\star\)
			\State Set \(U_j^{t}=U_j^{t-1}\) for all \(j\ne k_t\)
			\State Solve \eqref{outer_3} to obtain \((y^{t,\star},S_t^\star)\) and \(L_t\)
		\EndFor
		\State \Return \((L_{t_{\max}-1},y^{t_{\max}-1,\star})\)
	\end{algorithmic}
\end{algorithm}

To illustrate the behavior of Algorithm~\ref{algo}, we consider the partitions \( \alpha = \{1, 1, \dots, 1\} \) and \( \beta = \{2, 2, 2, 2, 2\} \),
and the following semidefinite program:
\begin{equation}
	\label{ex1}
	\begin{aligned}
		\min_{x_1,x_2}\quad & -x_1 - x_2   \\
		\text{s.t.}\quad              & I_{10} + x_1 A + x_2 B \in \mathbb{S}_+^{10},
	\end{aligned}
\end{equation}
where \( A \) and \( B \) are randomly generated symmetric matrices of size \( 10 \times 10 \).

\begin{figure*}[t]
	\centering
	\begin{subfigure}[t]{0.44\textwidth}
		\centering
		\includegraphics[width=\textwidth]{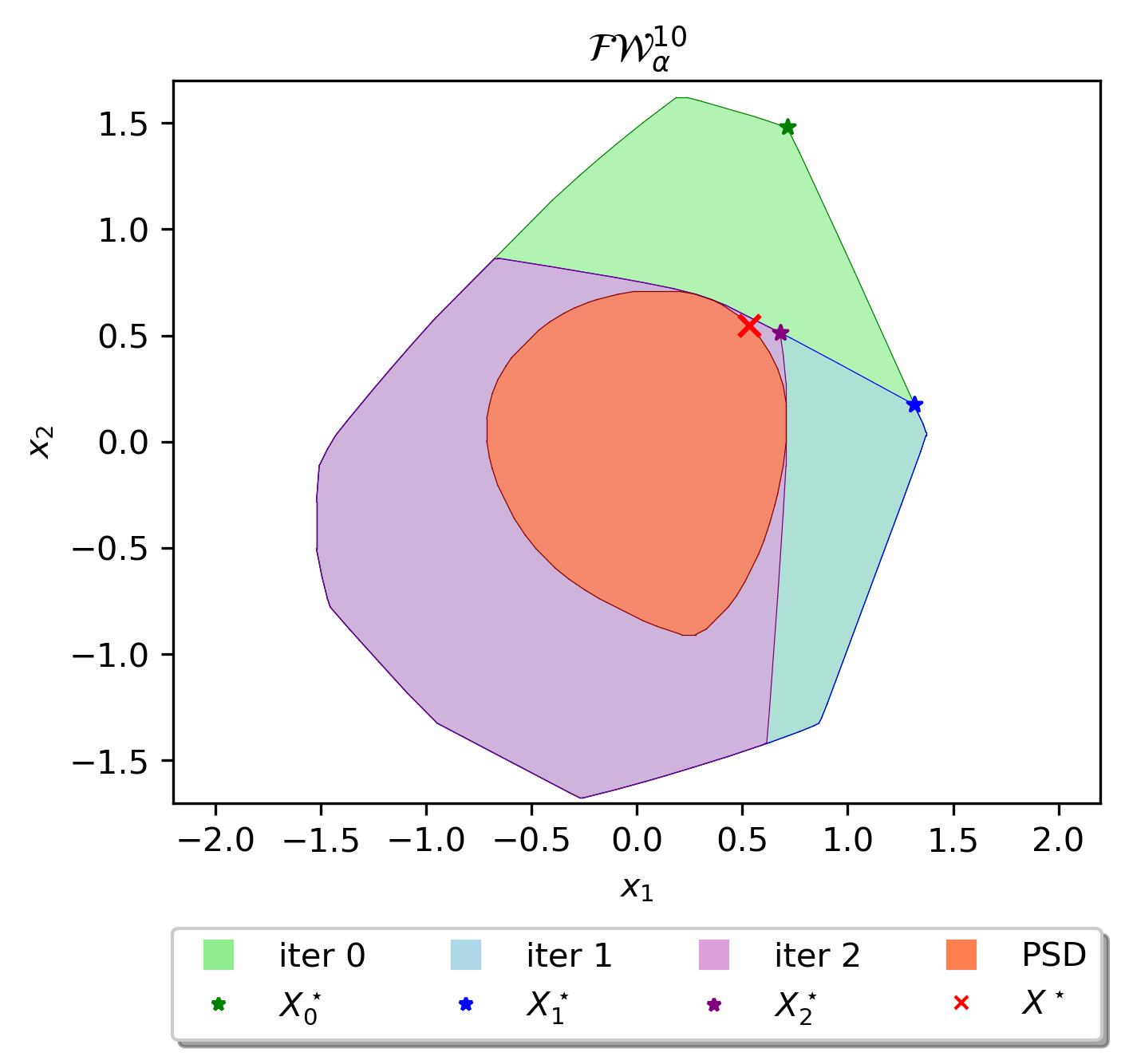}
		\caption{}
		\label{out1}
	\end{subfigure}
	\hfill
	\begin{subfigure}[t]{0.44\textwidth}
		\centering
		\includegraphics[width=\textwidth]{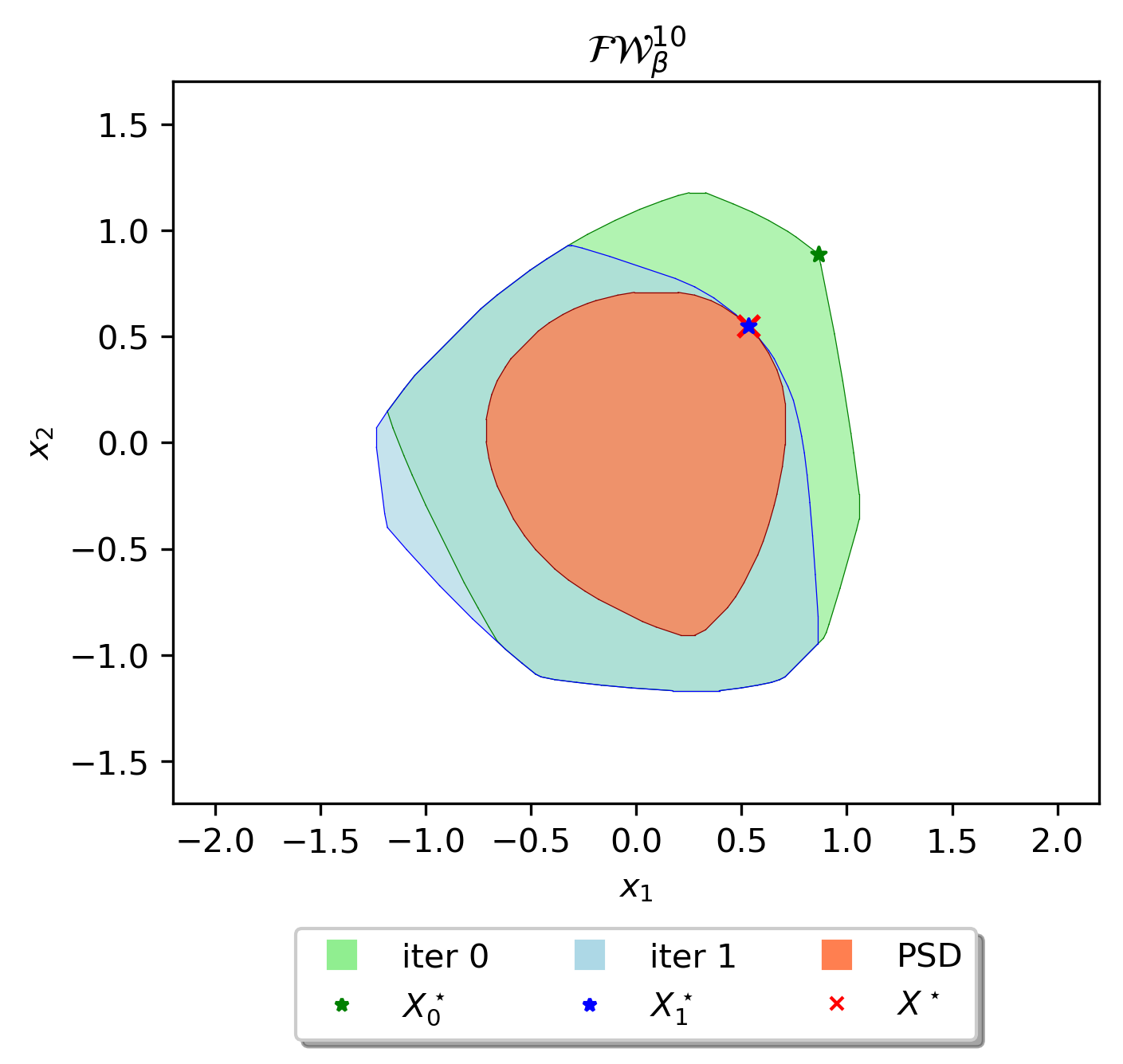}
		\caption{}
		\label{out2}
	\end{subfigure}
	% \hfill
	\vskip\baselineskip
	\begin{subfigure}[t]{0.44\textwidth}
		\centering
		\includegraphics[width=\textwidth]{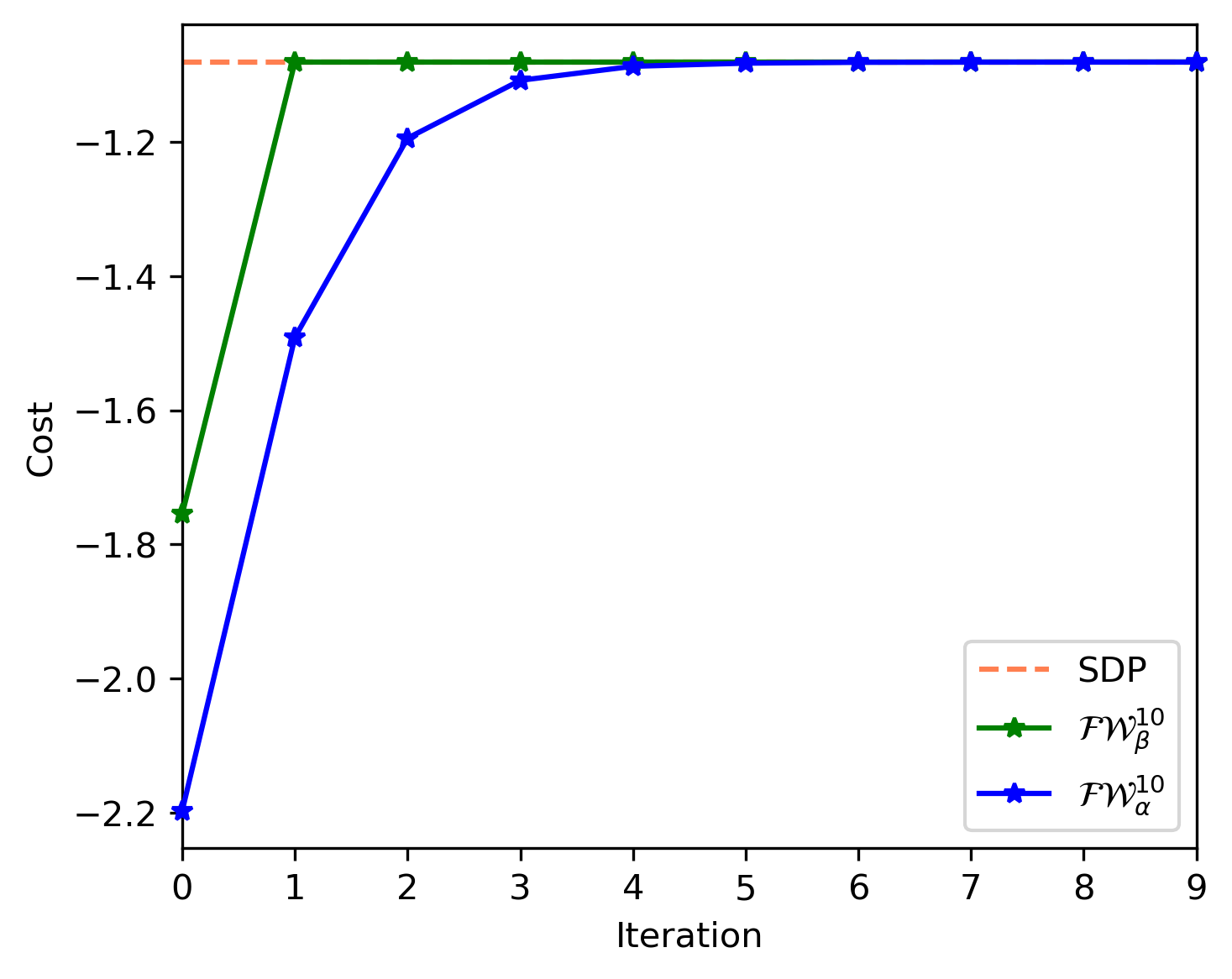}
		\caption{}
		\label{out3}
	\end{subfigure}
	\caption[Outer approximations for the two-variable example]{Outer approximations of~\eqref{ex1} by Algorithm~\ref{algo}. (a) Feasible regions
	at \(t=0,1,2\) for partition \(\alpha\). (b) Feasible regions at \(t=0,1\) for partition \(\beta\). (c) Lower bounds for both partitions and
	the original SDP optimum.}
	\label{fig3}
\end{figure*}

Figure~\ref{fig3} shows Algorithm~\ref{algo} for both partitions. In Figure~\ref{out1}, the orange region is the feasible set of the original SDP.
The green, blue, and purple regions show the relaxations for partition \(\alpha\) at \(t=0,1,2\), with stars marking the corresponding optimizers.
The red cross marks the original SDP optimizer. For this instance, the coarser partition \(\beta\) reaches a lower bound close to the SDP optimum
after one update (\(t=1\)), as shown in Figure~\ref{out3}.

In Figure~\ref{out2}, the second feasible region extends beyond the first on the left, while the lower bound improves in Figure~\ref{out3}. Thus
the feasible sets can be nonnested even when the bound improves. The following theorem gives a sufficient condition for a replacement step to
preserve the previous bound.

\begin{theorem}[Monotonicity under constraint inactivity]
	\label{thm:replacement-monotonicity}
	Let \(y^{t-1,\star}\) be an optimizer of the relaxation at iteration \(t-1\) of Algorithm~\ref{algo}. If the block selected by \eqref{index}
	satisfies
	\[
		U_{k_t}^{t-1}S_{t-1}^\star(U_{k_t}^{t-1})^\top\succ0,
	\]
	then deleting this block preserves \(L_{t-1}\), and the next lower bound satisfies \(L_t\ge L_{t-1}\). If, in addition, \(y^{t-1,\star}\) is
	unique, \(S_{t-1}^\star\) has a negative eigenvalue, and the next relaxation attains its minimum, then \(L_t>L_{t-1}\).
\end{theorem}

\begin{proof}
	Let \(\mathcal Y\) be the feasible set after deleting block \(k_t\) and before adding its replacement. Suppose some \(\tilde y\in\mathcal Y\)
	satisfies \(-b^\top\tilde y<L_{t-1}\). For \(0\le\theta\le1\), the point \(y_\theta=(1-\theta)y^{t-1,\star}+\theta\tilde y\) satisfies the
	retained constraints by convexity. The deleted block is positive definite at \(y^{t-1,\star}\), so by continuity it stays positive definite at
	\(y_\theta\) for sufficiently small \(\theta>0\). Such a point is feasible for the old relaxation and has objective
	\[
		-b^\top y_\theta=(1-\theta)L_{t-1}+\theta(-b^\top\tilde y)<L_{t-1},
	\]
	a contradiction. Thus the minimum over \(\mathcal Y\) is \(L_{t-1}\), attained at \(y^{t-1,\star}\). Adding the replacement constraint restricts
	\(\mathcal Y\), so \(L_t\ge L_{t-1}\).

	If the old optimizer is unique, the same segment argument rules out a distinct point of \(\mathcal Y\) with objective \(L_{t-1}\). Indeed,
	a short step toward such a point would give a second optimizer of the old relaxation. Thus \(y^{t-1,\star}\) remains the unique optimizer
	over \(\mathcal Y\). When \(S_{t-1}^\star\) has a negative eigenvalue, the replacement block includes an eigenvector for its smallest eigenvalue
	and thus excludes \(y^{t-1,\star}\). Any attained minimum of the new relaxation therefore satisfies \(L_t>L_{t-1}\).
\end{proof}

Under the inactivity condition, any points admitted by deleting the block have objective at least \(L_{t-1}\). The selection rule~\eqref{index}
meets the inactivity hypothesis whenever at least one current block is inactive at the current optimizer.

\begin{remark}[Conic-dual feasibility after replacement]
	\label{rem:replacement-dual-feasibility}
	Under the hypotheses of Theorem~\ref{thm:replacement-monotonicity}, if the conic dual of the relaxation at iteration \(t-1\) attains
	\(L_{t-1}\) with PSD multipliers \(Z_k^{t-1}\), then complementary slackness gives
	\(\langle Z_{k_t}^{t-1}, U_{k_t}^{t-1}S_{t-1}^\star(U_{k_t}^{t-1})^\top\rangle=0\), so positive definiteness of the discarded block forces
	\(Z_{k_t}^{t-1}=0\). Retaining the remaining multipliers and assigning the zero matrix to the replacement block leaves the dual equality
	constraints unchanged and therefore gives a feasible point for the conic dual at iteration \(t\).
\end{remark}

\begin{example}[A decrease after replacing an active block]
The inactivity condition in Theorem~\ref{thm:replacement-monotonicity} cannot be dropped in general. If every block is active at the current
optimizer, replacing one of them can strictly decrease the lower bound. To see this, consider~\eqref{sdp} with \(b=(-1,-1/4)^\top\) and
\[
	C=\begin{pmatrix}1&-1&0\\-1&1&0\\0&0&4\end{pmatrix},\qquad
	A_1=\begin{pmatrix}0&-1&0\\-1&0&0\\0&0&0\end{pmatrix},\qquad
	A_2=\begin{pmatrix}0&0&-2\\0&0&-2\\-2&-2&0\end{pmatrix}.
\]
Both the primal and dual SDPs are strictly feasible. For the primal, the symmetric matrix with unit diagonal and entries \(X_{12}=1/2\),
\(X_{13}=X_{23}=1/32\) satisfies the equality constraints and is strictly diagonally dominant. For the dual, \(y=(1,0)^\top\) gives the positive
definite slack \(\operatorname{diag}(1,1,4)\).

With the trivial partition \(\alpha=\{1,1,1\}\), the initial block constraints give \(0\leq y_1\leq 2\) and \(|y_2|\leq 1\). The objective
\(y_1+y_2/4\) has the unique minimizer \(y^{0,\star}=(0,-1)^\top\), with \(L_0=-1/4\). All three blocks are active at this point, and
lexicographic tie-breaking selects block \((1,2)\) for replacement.

The two smallest eigenvalues of \(S_0^\star\) are \(2-2\sqrt{3}\) and \(2\). Let \(V\) have the corresponding orthogonal eigenvectors
\((1,1,\sqrt{3}-1)^\top\) and \((1,-1,0)^\top\) as columns. At \(\tilde y=(-1,1)^\top\), both retained blocks are PSD and
\(V^\top(C-\tilde y_1 A_1-\tilde y_2 A_2)V=6I_2\). Normalizing the columns of \(V\) preserves positive definiteness of this block, so
\(\tilde y\) is feasible after replacement. Thus \(L_1\leq-3/4<-1/4=L_0\).
\end{example}

The replacement rule determines which block is updated, while the initial partition fixes the number and orders of the blocks. Coarsening a
partition gives an initial outer approximation that is at least as tight, with fewer PSD blocks of larger order. The larger blocks may be more
expensive to process individually, but their smaller number can reduce the total effort per iteration. The computational trade-off therefore
depends on the partition and the problem data.

\subsection{Hybrid Polyhedral--Semidefinite Scheme}

Algorithm~\ref{algo} maintains \(\binom{p}{2}\) PSD block constraints at every iteration, which can be costly when \(p\) is large. To reduce
this cost, we introduce a hybrid scheme that starts from the same initial relaxation~\eqref{outer_2} and then combines selected PSD blocks with
fixed polyhedral constraints in subsequent subproblems. After the initial solve, we retain a controlled subset of the initial blocks with the
smallest minimum eigenvalues, add one eigenvector PSD block, and impose linear inequalities from \(\mathcal D_n^\star\) or \(\mathcal{DD}_n^\star\)
in place of the discarded blocks. After this first hybrid step, one PSD block is replaced at each subsequent iteration.

Specifically, let \(y^{0,\star}\) be an optimizer of~\eqref{outer_2} and \(S_0^\star=C-\sum_{i=1}^m y_i^{0,\star}A_i\) its slack. Assign
index \(\bar k=\binom{p}{2}+1\) to the additional eigenvector PSD block, with order \(r_{\bar k}:=\max_{1\leq i<j\leq p}(\alpha_i+\alpha_j)\),
and let \(U_{\bar k}^1\in\mathbb R^{r_{\bar k}\times n}\) have as rows the orthonormal eigenvectors associated with the \(r_{\bar k}\)
smallest eigenvalues of \(S_0^\star\).

Let \(\lambda_k:=\lambda_{\min}(U_k^0 S_0^\star(U_k^0)^\top)\) for \(k=1,\dots,\binom{p}{2}\). Given a threshold \(\varepsilon>0\) and integers
\(1\leq \kappa_{\min}\leq \kappa_{\max}\leq \binom{p}{2}\) that bound the number of retained coordinate blocks, we define
\begin{equation}\label{kappa}
	\kappa := \min\left\{ \max\left\{ |\left\{ k \;:\; \lambda_k \leq \varepsilon \right\}|,\; \kappa_{\min} \right\},\; \kappa_{\max} \right\},
\end{equation}
and take \(\bar{K}_{\varepsilon}\subseteq\{1,\dots,\binom{p}{2}\}\) to be the set of indices corresponding to the \(\kappa\) smallest values of
\(\lambda_k\) (breaking ties in lexicographic order of the coordinate pairs). Without the bounds \(\kappa_{\min}\) and \(\kappa_{\max}\), this
selection reduces to \(\{k:\lambda_k\leq\varepsilon\}\); for brevity, we suppress \(\kappa_{\min}\) and \(\kappa_{\max}\) in the notation.
Combining the retained coordinate blocks with the added eigenvector block yields the hybrid block index set
\begin{equation}\label{K_def}
	K_\varepsilon = \bar{K}_\varepsilon\cup \{\bar{k}\}.
\end{equation}
For \(t\geq1\), the hybrid subproblem uses the current PSD blocks indexed by \(K_\varepsilon\) and is given by
\begin{equation}
	\label{outer_DDn}
	\begin{aligned}
		L_t := \min_{y,S}\quad & -b^\top y  \\
		\text { s.t. }\quad & S + \sum_{i=1}^m y_i A_i = C  \\
		                    & U_k^t S (U_k^t)^\top \in\mathbb{S}^{r_k}_+, \;\;k\in K_\varepsilon, \\
		                    & S \in \mathcal{K}^\star,
	\end{aligned}
\end{equation}
where \(\mathcal K\in\{\mathcal D_n,\mathcal{DD}_n\}\). At the first hybrid iteration \(t=1\), we retain the selected coordinate matrices by
setting \(U_k^1=U_k^0\) for \(k\in\bar K_\varepsilon\). At each subsequent iteration \(t\geq2\), we select a block with the largest minimum
eigenvalue:
\begin{equation}\label{index_hybrid}
	k_t\in\arg\max_{k\in K_\varepsilon}\lambda_{\min}\!\left(U_k^{t-1}S_{t-1}^\star(U_k^{t-1})^\top\right).
\end{equation}
We set the rows of \(U_{k_t}^t\) to the orthonormal eigenvectors associated with the \(r_{k_t}\) smallest eigenvalues of \(S_{t-1}^\star\) and
keep the other matrices unchanged, setting \(U_j^t=U_j^{t-1}\) for \(j\in K_\varepsilon\setminus\{k_t\}\).

Every hybrid subproblem uses the same polyhedral constraints. Algorithm~\ref{algo2} summarizes the hybrid updates. With exact solves, either
algorithm can stop early when \(\lambda_{\min}(S_t^\star)\geq0\); in that case \(L_t=-d^\star\), and it returns \((L_t,y^{t,\star})\).

\begin{algorithm}[t]
	\caption{\enskip Iterative hybrid outer approximation scheme}
	\label{algo2}
	\begin{algorithmic}[1]
		\Require \(b\in\mathbb{R}^m,\; C,\, A_i \in \mathbb{S}^n \), number of solves \(t_{\max}\geq 2\), a partition
		$\alpha$, $\varepsilon$, $\kappa_{\min}$, $\kappa_{\max}$, and \(\mathcal K\in\{\mathcal D_n,\mathcal{DD}_n\}\)
		\Ensure Last computed lower bound on \(-d^\star\) and corresponding relaxation optimizer
		\State Initialize \(\{U_k^0\}\) with \(\{E_{ij}^\alpha\}\) and solve \eqref{outer_2} to obtain \((y^{0,\star},S_0^\star)\) and \(L_0\)
		\State Form \(\bar K_\varepsilon\) and \(K_\varepsilon\) using \eqref{kappa}--\eqref{K_def}, and set \(U_k^1=U_k^0\) for
		\(k\in\bar K_\varepsilon\)
		\State Set the rows of \(U_{\bar k}^1\) to the orthonormal eigenvectors for the \(r_{\bar k}\) smallest eigenvalues of \(S_0^\star\)
		\State Solve \eqref{outer_DDn} for \(t=1\) to obtain \((y^{1,\star},S_1^\star)\) and \(L_1\)
		\For{\(t=2,\dots,t_{\max}-1\)}
			\State Find \(k_t\in K_\varepsilon\) using \eqref{index_hybrid}
			\State Set the rows of \(U_{k_t}^{t}\) to the orthonormal eigenvectors for the \(r_{k_t}\) smallest eigenvalues of \(S_{t-1}^\star\)
			\State Set \(U_j^{t}=U_j^{t-1}\) for all \(j\in K_\varepsilon\setminus\{k_t\}\)
			\State Solve \eqref{outer_DDn} to obtain \((y^{t,\star},S_t^\star)\) and \(L_t\)
		\EndFor
		\State \Return \((L_{t_{\max}-1},y^{t_{\max}-1,\star})\)
	\end{algorithmic}
\end{algorithm}

Since \(\mathbb S_+^n\subseteq\mathcal K^\star\) for either choice of \(\mathcal K\), every feasible point of the original dual SDP is feasible for
the hybrid relaxation. Thus \(L_t\leq-d^\star\), and an optimal hybrid pair with \(S_t^\star\succeq0\) certifies \(L_t=-d^\star\) by the same argument
as in Proposition~\ref{prop:outer-validity}. If \(X_0\in\mathcal K\) is primal-feasible, then
\(b^\top y=\langle C,X_0\rangle-\langle S,X_0\rangle\leq\langle C,X_0\rangle\) for every feasible hybrid pair. Hence \(L_t\geq-\langle C,X_0\rangle\)
for all hybrid subproblems.

While \(\mathcal D_n^\star\) is described by \(n\) scalar linear inequalities, it provides a weaker approximation because it does not restrict
off-diagonal entries. The standard representation of \(\mathcal{DD}_n^\star\) uses \(n^2\) scalar linear inequalities, controlling these entries
and providing a tighter approximation. Numerical experiments indicate that, with suitable retention parameters, both cones perform well in practice
when combined with the retained PSD blocks.

The following corollary applies the inactivity argument to the first hybrid step and the subsequent replacements.
\begin{corollary}[Monotonicity of the hybrid algorithm]
	\label{cor:hybrid-monotonicity}
	For Algorithm~\ref{algo2}, the following bounds hold.
	\begin{enumerate}
		\item Let \((y^{0,\star},S_0^\star)\) be an optimal solution of the initial relaxation. If
		\[
			U_k^0 S_0^\star(U_k^0)^\top\succ0
			\quad\text{for every }k\notin\bar K_\varepsilon,\quad k=1,\dots,\binom{p}{2},
		\]
		then \(L_1\geq L_0\).
		\item For \(t\geq2\), let \((y^{t-1,\star},S_{t-1}^\star)\) be an optimizer of the hybrid relaxation at iteration \(t-1\). If the block
		selected by \eqref{index_hybrid} satisfies
		\[
			U_{k_t}^{t-1}S_{t-1}^\star(U_{k_t}^{t-1})^\top\succ0,
		\]
		then \(L_t\geq L_{t-1}\).
	\end{enumerate}
	Under the inactivity hypothesis of the applicable part, the inequality is strict if the optimizer before the update is unique, its slack has
	a negative eigenvalue, and the next relaxation attains its minimum.
\end{corollary}

\begin{proof}
	At initialization, \(S_0^\star\in(\mathcal{FW}_\alpha^n)^\star\subseteq\mathcal{SDD}_n^\star\subseteq\mathcal K^\star\). Thus the initial
	optimizer satisfies the polyhedral constraints. Every discarded block is positive definite there, so the segment argument in
	Theorem~\ref{thm:replacement-monotonicity} applies simultaneously to these finitely many blocks. Consequently, the pruned problem with the
	polyhedral constraints has minimum \(L_0\). Adding the eigenvector block \(U_{\bar k}^1\) further restricts its feasible set
	and gives \(L_1\geq L_0\).

	For subsequent iterations, the polyhedral constraints remain fixed and define a convex set. Including them among the retained constraints,
	the same argument in Theorem~\ref{thm:replacement-monotonicity} gives \(L_t\geq L_{t-1}\).

	In either part, the same segment argument also preserves uniqueness after deleting the positive-definite blocks. If the old slack has a negative
	eigenvalue, the new eigenvector block excludes the old optimizer. Any attained minimum of the next relaxation therefore has a strictly larger
	objective value.
\end{proof}

At any step covered by Corollary~\ref{cor:hybrid-monotonicity}, a finite previous bound also guarantees a finite new bound. For the selection
rule~\eqref{kappa}, the condition in part~1 holds whenever \(\kappa_{\max}\geq|\{k:\lambda_k=0\}|\), since every initially active block is then
retained. Thus, whenever the initial relaxation has an attained optimum, setting \(\kappa_{\max}=\binom{p}{2}\) guarantees \(L_1\geq L_0\) without
requiring an advance bound on the number of active blocks. This choice does not force all initial blocks to be retained. Retaining more PSD blocks
alongside the polyhedral constraints \(\mathcal K^\star\) can increase memory usage and solution time. A smaller \(\kappa_{\max}\) limits the
number of PSD blocks after initialization to at most \(\kappa_{\max}+1\), but may discard active initial blocks and yield a first hybrid bound
below \(L_0\).

One may also discard every initial block with \(\lambda_k>0\) while retaining all blocks with \(\lambda_k=0\). The segment argument in the proof
above shows that this pruning preserves \(L_0\) before the new eigenvector block is added. However, blocks with small positive minimum eigenvalues
can still restrict the feasible region near \(y^{0,\star}\). Retaining such blocks cannot weaken the first hybrid bound when the polyhedral
constraints and the new eigenvector block are unchanged. The parameters \(\varepsilon\) and \(\kappa_{\min}\) allow additional blocks to be
retained for this purpose, subject to the cap \(\kappa_{\max}\).

\begin{figure*}[t]
	\centering
	\begin{subfigure}[t]{0.32\textwidth}
		\centering
		\includegraphics[width=\textwidth]{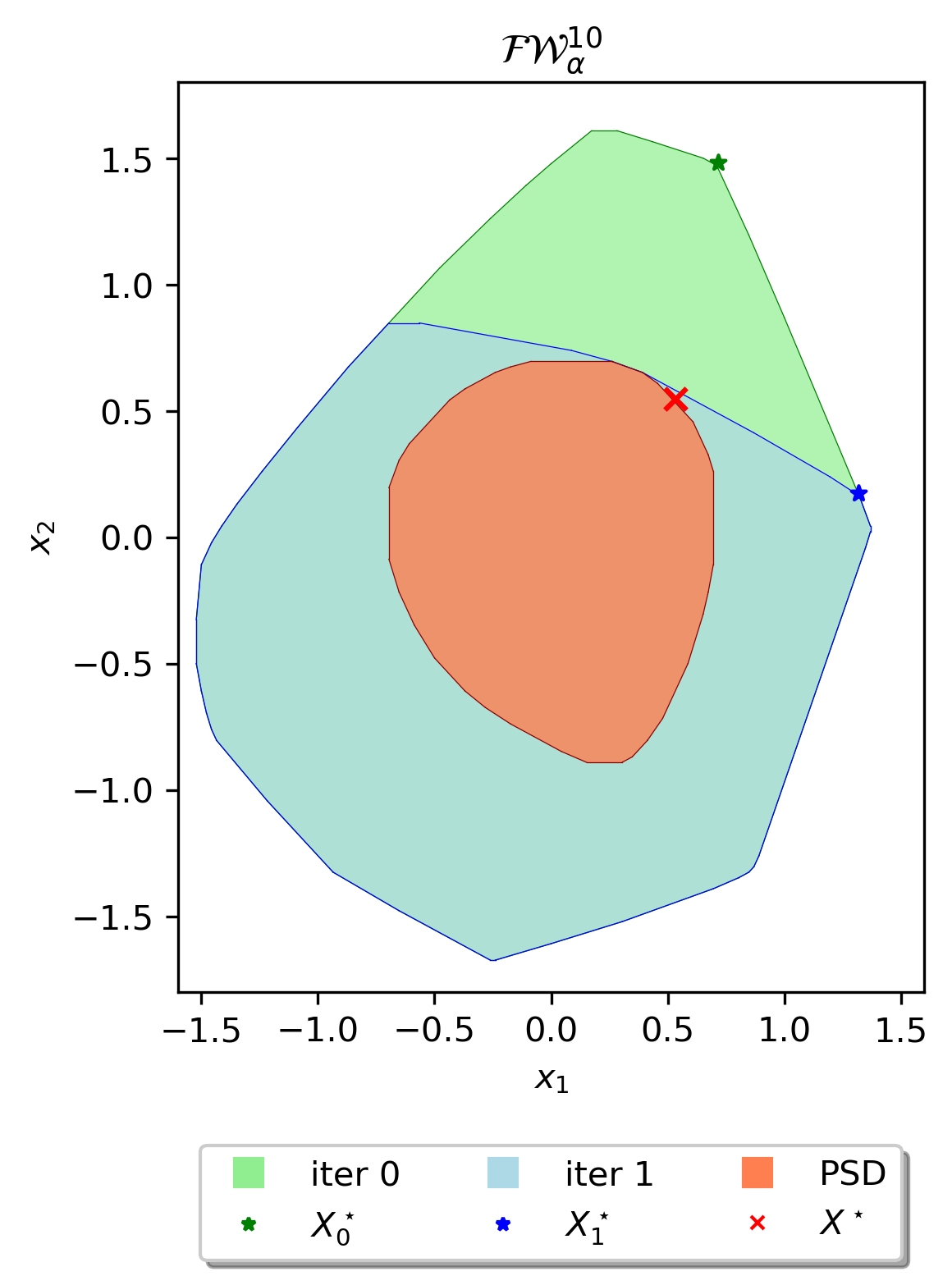}
		\caption{}
		\label{outer_FW}
	\end{subfigure}
	\hfill
	\begin{subfigure}[t]{0.32\textwidth}
		\centering
		\includegraphics[width=\textwidth]{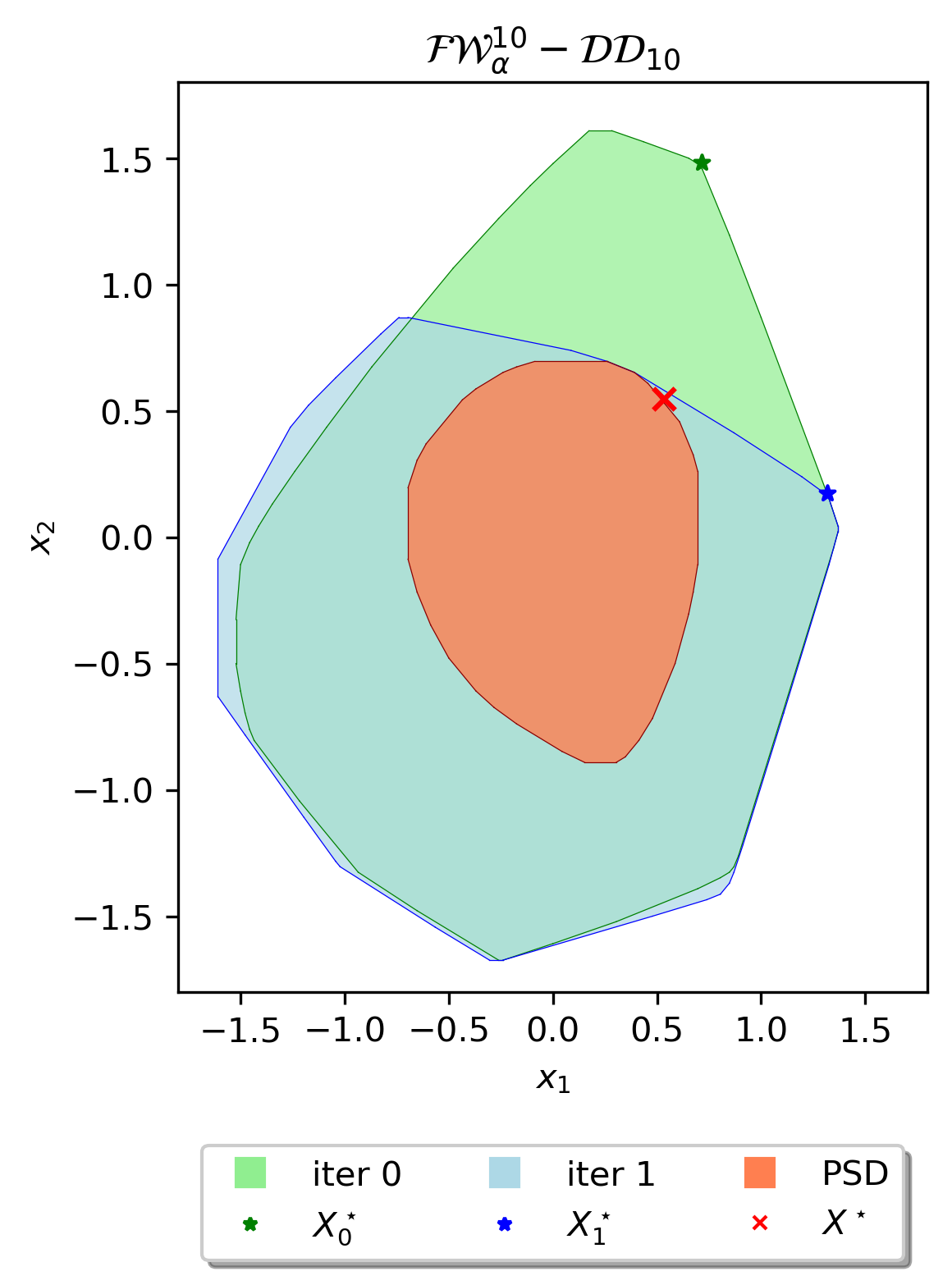}
		\caption{}
		\label{outer_DDn_set}
	\end{subfigure}
	\hfill
	\begin{subfigure}[t]{0.32\textwidth}
		\centering
		\includegraphics[width=\textwidth]{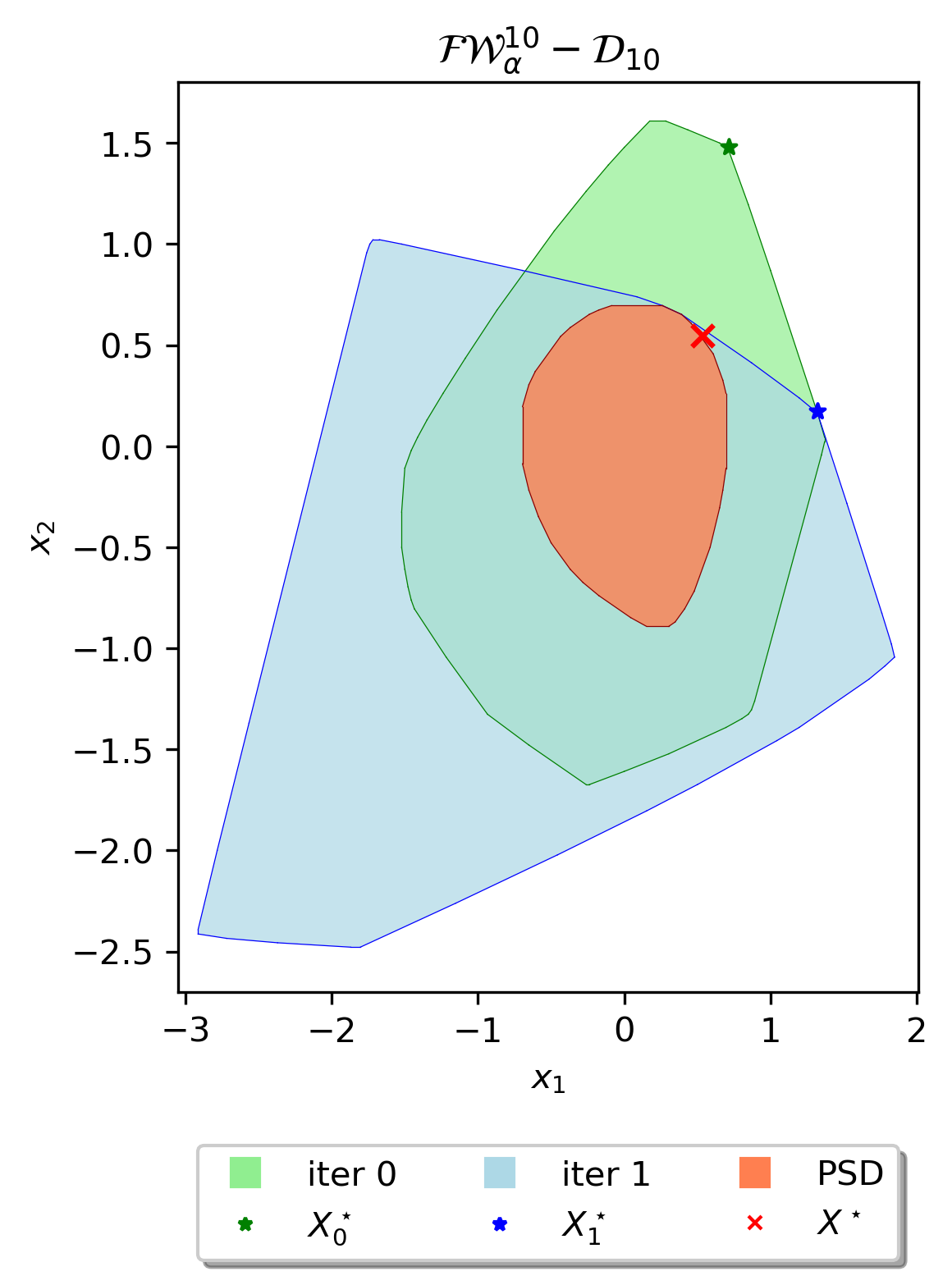}
		\caption{}
		\label{outer_Dn}
	\end{subfigure}
	\caption{Feasible regions at \(t=0\) and \(t=1\) for Algorithms~\ref{algo} and~\ref{algo2} applied to problem~\eqref{ex1}.
	(a) Algorithm~\ref{algo}. (b) Algorithm~\ref{algo2} with \(\mathcal{DD}_n^\star\).
	(c) Algorithm~\ref{algo2} with \(\mathcal{D}_n^\star\).}
	\label{example2}

\end{figure*}

Figure~\ref{example2} depicts the behavior of Algorithm~\ref{algo2} on problem~\eqref{ex1}, using the same generated matrices and the partition
$\alpha=\{1,1,\dots,1\}$. Panels (a)--(c) show the feasible set of~\eqref{ex1} and the relaxations at \(t=0\) and \(t=1\) for Algorithm~\ref{algo}
and the two hybrid variants.

At \(t=0\), both algorithms solve the same relaxation with 45 PSD blocks of order two. At \(t=1\), the capped selection rule~\eqref{kappa}, with
threshold \(\varepsilon=10^{-3}\), retains \(\kappa=3\) coordinate PSD blocks. One eigenvector block of order \(r_{\bar k}=2\) is added, together
with the linear constraints from \(\mathcal{DD}_n^\star\) or \(\mathcal{D}_n^\star\). The hybrid model therefore contains four PSD blocks, all of
order two. In this example, both hybrid variants give the same \(t=1\) optimizer as Algorithm~\ref{algo}, with larger feasible regions in other
directions.

\subsection{Objective Error Bounds and Conditional Convergence}

For both algorithms, the smallest eigenvalue of the slack also gives a bound on the objective error. The next result combines this estimate with
the eigenvector update.

\begin{proposition}[Objective error and consecutive iterates]
	\label{prop:spectral-gap}
	Under the assumptions of Section~\ref{sec2}, let \(X^\star\) be an optimal solution of~\eqref{sdp_p} with \(\operatorname{tr}(X^\star)\le R\)
	for some \(R>0\). Consider a subproblem of either algorithm with an attained finite optimum \((y^{t,\star},S_t^\star)\). Let
	\[
		\eta_t:=\max\{0,-\lambda_{\min}(S_t^\star)\},
		\qquad M:=\left(\sum_{i=1}^m\|A_i\|_2^2\right)^{1/2},
	\]
	where \(\|A_i\|_2\) denotes the spectral norm. The objective error satisfies \(0\le -d^\star-L_t\le R\eta_t\). If the next subproblem also
	has an attained finite optimum \((y^{t+1,\star},S_{t+1}^\star)\), then
	\begin{equation}\label{eq:spectral-gap}
		0\le -d^\star-L_t\le R\eta_t \le RM\|y^{t+1,\star}-y^{t,\star}\|_2.
	\end{equation}
\end{proposition}

\begin{proof}
	Every feasible point of~\eqref{sdp_d} is feasible for either relaxation, so \(L_t\le-d^\star\). Strong duality and primal feasibility give
	\[-d^\star-L_t =-\langle C,X^\star\rangle+\sum_{i=1}^m y_i^{t,\star}\langle A_i,X^\star\rangle =-\langle S_t^\star,X^\star\rangle.\]
	Since \(S_t^\star+\eta_t I_n\succeq0\) and \(X^\star\succeq0\),
	\[-\langle S_t^\star,X^\star\rangle\le\eta_t\operatorname{tr}(X^\star)\le R\eta_t.\]
	If \(\eta_t=0\), the last inequality in~\eqref{eq:spectral-gap} is immediate. Otherwise, let \(v_t\) be a unit eigenvector of \(S_t^\star\)
	for \(\lambda_{\min}(S_t^\star)=-\eta_t\) included in the new block. In both algorithms, \(v_t\) lies in the row space of that block at
	iteration \(t+1\), including the first hybrid update. Feasibility of the next solution therefore gives \(v_t^\top S_{t+1}^\star v_t\ge0\).
	Hence
	\[
		\begin{aligned}
			\eta_t
			&\le v_t^\top(S_{t+1}^\star-S_t^\star)v_t\\
			&=\sum_{i=1}^m(y_i^{t,\star}-y_i^{t+1,\star})\,v_t^\top A_i v_t\\
			&\le\sum_{i=1}^m|y_i^{t+1,\star}-y_i^{t,\star}|\,\|A_i\|_2\\
			&\le M\|y^{t+1,\star}-y^{t,\star}\|_2,
		\end{aligned}
	\]
	where the last step uses the Cauchy--Schwarz inequality.
\end{proof}

\begin{remark}[Conditional convergence]
	Suppose either algorithm is continued indefinitely, every subproblem has an attained finite optimum, and the trace bound in
	Proposition~\ref{prop:spectral-gap} holds. If
	\[
		\|y^{t+1,\star}-y^{t,\star}\|_2\longrightarrow0,
	\]
	then~\eqref{eq:spectral-gap} and the proof above give \(\eta_t\to0\) and \(L_t\to-d^\star\). By continuity, every accumulation point
	\(\bar y\) (that is, every limit of a convergent subsequence) satisfies
	\[
		C-\sum_{i=1}^m\bar y_i A_i\succeq0,\qquad b^\top\bar y=d^\star,
	\]
	and is therefore optimal for~\eqref{sdp_d}. This conclusion is conditional on the differences between consecutive iterates tending to zero.
	Inactivity is not required for~\eqref{eq:spectral-gap}.
\end{remark}

When \(R\) is known, the test \(R\eta_t\leq\tau\) certifies an absolute objective error of at most \(\tau\) for a prescribed tolerance \(\tau>0\),
using only the current solve. For example, the Max-Cut SDP relaxation considered in Section~\ref{sec4} includes the equality constraint
\(\operatorname{diag}(X)=\boldsymbol{1}\), which implies \(\operatorname{tr}(X)=n\), so we can take \(R=n\). In this constant-trace setting, the
spectral correction corresponds to shifting the slack to positive semidefiniteness, as used in~\cite{burer2005local}.

\begin{remark}[Replacement versus cut accumulation]
	\label{rem:replacement-accumulation}
	Theorem~\ref{thm:replacement-monotonicity} and Corollary~\ref{cor:hybrid-monotonicity} give nondecreasing bounds under their conditions on
	inactivity. They give strict improvement when the current optimizer is unique, its slack has a negative eigenvalue, and the next minimum is
	attained. These guarantees concern individual updates. The convergence statement above assumes that consecutive iterates approach one another.

	If each new eigenvector block is instead appended and all preceding constraints are retained, the feasible sets are nested and the bounds are
	nondecreasing. With exact attained subproblem minima and a common compact set containing the iterates, the standard cutting-plane convergence
	argument gives \(L_t\to-d^\star\) and optimality of every accumulation point. Each appended PSD block enforces the scalar cut associated with
	a minimum-eigenvalue eigenvector, so the same argument applies to blocks of higher order. See~\cite[Theorem~1]{bertsimas2020polyhedral} for
	the corresponding convergence analysis with eigenvector cuts, and~\cite{ahmadi2017optimization} for their use in structured cone approximations.
	For an accumulation variant of Algorithm~\ref{algo2}, nesting holds from the first hybrid relaxation (\(t=1\)) onward. Accumulation increases
	the number of PSD blocks at each update.
\end{remark}

%==========================================================================================================================================

\section{Numerical Results}\label{sec4}

In this section, we evaluate the approximation accuracy, computation time, and memory usage of Algorithms~\ref{algo} and~\ref{algo2}. The experiments
begin with 100 randomly generated SDPs to examine the evolution of the bounds over successive iterations. On selected SDPLIB
instances~\cite{borchers1999sdplib}, we compare the two algorithms and benchmark Algorithm~\ref{algo} against the iterative inner approximation
method~\cite{ahmadi2017sum,liao2022iterative}. We next assess scalability on large-scale dense SDPs and Max-Cut relaxations. Finally, we apply
Algorithm~\ref{algo} to a limit-analysis problem involving many small PSD cones.

All experiments except the limit-analysis case used MOSEK 11.0 through its C API. The computations were performed at the Toubkal high-performance
computing facility at Mohammed VI Polytechnic University (UM6P), on compute nodes equipped with Intel Xeon Platinum 8276L processors, with 24 CPU
threads and 80 GB of memory available.

To assess objective accuracy, we compare the outer approximation value $L_t$ with $-d^\star=-p^\star$ using the relative objective
gap~\cite{ahmadi2017sum,liao2022iterative,wang2021polyhedral}
\begin{equation*}
    \mathrm{gap}_t := \frac{|L_t+p^\star|}{|p^\star|}\times100\%,\qquad p^\star\neq0,
\end{equation*}
where $p^\star$ is the reference objective value obtained by solving the full SDP.

To apply comparable retention bounds in Algorithm~\ref{algo2} across partitions producing different numbers of PSD cones, we specify retention
proportions $0\leq\rho_{\min}\leq\rho_{\max}\leq 1$ and set
\[
	\kappa_{\min}=\left\lfloor\rho_{\min}\binom{p}{2}\right\rfloor, \qquad \kappa_{\max}=\left\lfloor\rho_{\max}\binom{p}{2}\right\rfloor,
\]
where $p$ is the number of blocks in the partition $\alpha$ (all tested settings satisfy $\kappa_{\min}\geq 1$). In all experiments in this section
that use Algorithm~\ref{algo2}, the activity threshold is fixed at $\varepsilon=10^{-5}$. Throughout the tables and figures of this section, for a
given partition $\alpha$, the labels $\mathcal{FW}_\alpha$, $\mathcal{FW}_\alpha$-$\mathcal{DD}_n$, and $\mathcal{FW}_\alpha$-$\mathcal{D}_n$ denote
Algorithm~\ref{algo} and Algorithm~\ref{algo2} with the dual polyhedral cones $\mathcal{DD}_n^\star$ and $\mathcal{D}_n^\star$, respectively.
Specific uniform partitions (denoted $\alpha$, $\beta$, $\gamma$, and $\delta$) are defined locally in each subsection.

\subsection{Randomly Generated SDPs}

\begin{figure*}[b]
	\centering
	\includegraphics[width=\textwidth]{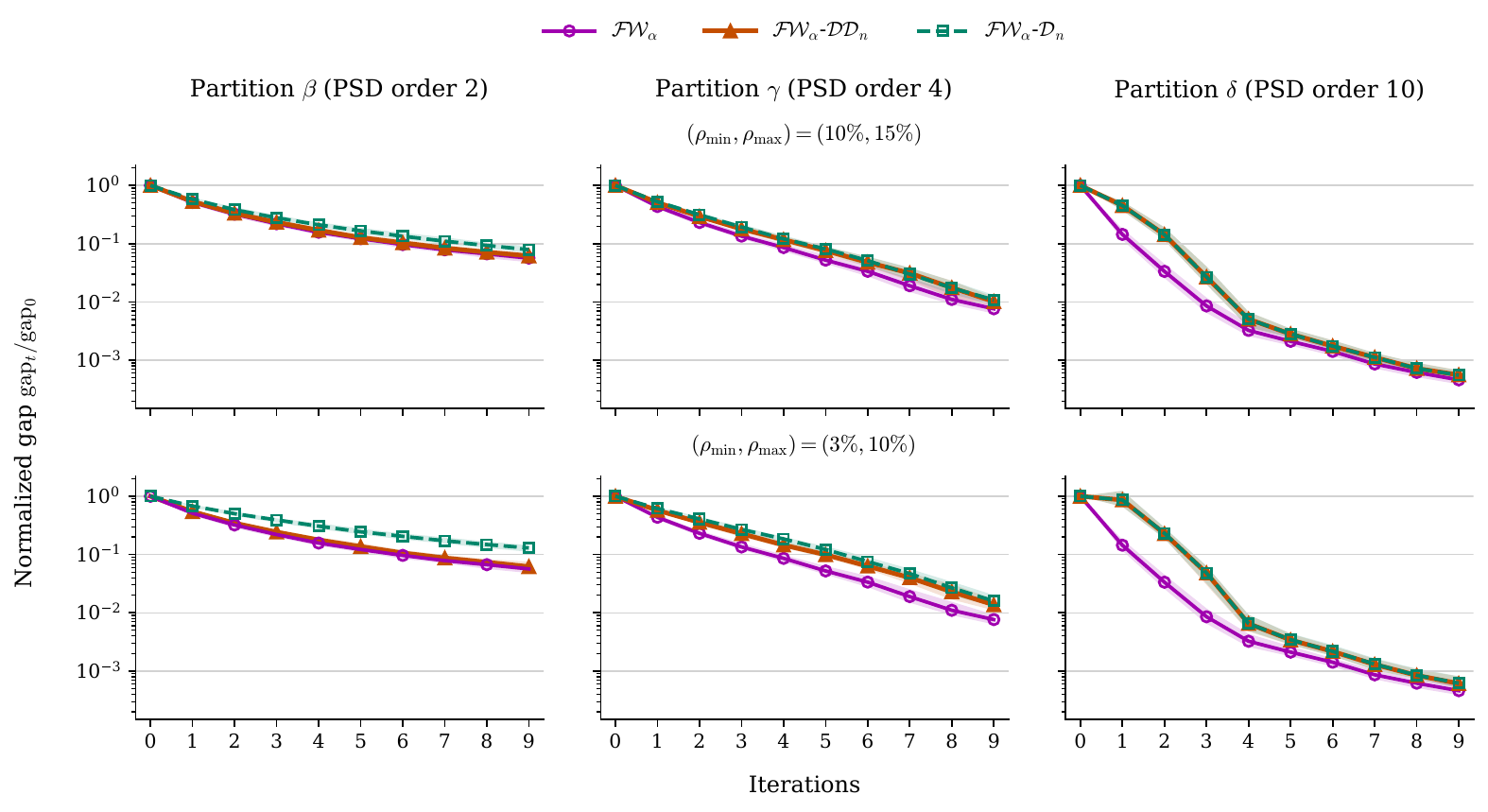}
	\caption{Normalized gap $\mathrm{gap}_t/\mathrm{gap}_0$ across 100 random SDPs ($n=100$, $m=50$) for uniform partitions $\beta$, $\gamma$, and
	$\delta$ under two retention settings. Curves show medians and shaded bands show interquartile ranges.}
	\label{fig:100sdps}
\end{figure*}

The purpose of this experiment is to examine the empirical gap reduction of Algorithms~\ref{algo} and~\ref{algo2}, as well as the influence of the
partition and the number of PSD cones retained by Algorithm~\ref{algo2}. We generated 100 random SDPs of the form~\eqref{sdp}, each with matrix
dimension $n=100$ and $m=50$ constraints. We considered the partition parameter $\alpha\in\{\beta,\gamma,\delta\}$, where $\beta=\{1,\dots,1\}$,
$\gamma=\{2,\dots,2\}$, and $\delta=\{5,\dots,5\}$. These partitions generate $4950$, $1225$, and $190$ PSD cones of orders $2$, $4$, and $10$,
respectively. Each method was run for ten approximation solves, indexed by $t=0,\dots,9$. We considered the two retention settings
$(\rho_{\min},\rho_{\max})=(10\%,15\%)$ and $(3\%,10\%)$. Since the initial gaps vary substantially across instances and partitions,
Figure~\ref{fig:100sdps} reports the normalized relative gap $\mathrm{gap}_t/\mathrm{gap}_0$.

Figure~\ref{fig:100sdps} shows that the median normalized gap decreases steadily for all three methods and all tested partitions. Coarser partitions
lead to faster relative gap reduction: the decrease is slowest under $\beta$, improves substantially under $\gamma$, and is fastest under $\delta$.
The underlying unnormalized gaps also confirm that the coarser partitions produce tighter bounds. The hybrid variants follow the same overall behavior
as Algorithm~\ref{algo}, despite retaining only a fraction of the initial PSD cones. The variant using $\mathcal{DD}_n^\star$ generally remains closer
to Algorithm~\ref{algo} than the variant using $\mathcal{D}_n^\star$, particularly for the finer partition $\beta$ and the more aggressive retention
setting $(3\%,10\%)$. Increasing the retention proportions from $(3\%,10\%)$ to $(10\%,15\%)$ generally improves the hybrid approximations, although
the difference becomes small for the coarser partition $\delta$.

Although the median trajectories decrease monotonically in every panel, replacing constraints does not theoretically guarantee monotonicity for every
individual instance. Algorithm~\ref{algo} exhibited strict gap reduction on all 100 instances for every tested
partition, as did both hybrid variants in five of the six partition--retention configurations. The only exception was the most aggressive
configuration, combining partition $\delta$ with $(\rho_{\min},\rho_{\max})=(3\%,10\%)$. In this case, the same 40 instances
exhibited a temporary gap increase for both hybrid variants when passing from the initial approximation to the first hybrid problem,
where most of the initial PSD cones are removed, consistent with Corollary~\ref{cor:hybrid-monotonicity} since $\kappa_{\max}=19$ may discard
active initial blocks. After this
transition, the gap decreased strictly at every remaining iteration for 97 of the 100 instances with $\mathcal{DD}_n^\star$ and 96 of the 100 instances
with $\mathcal{D}_n^\star$. For one instance with the \(\mathcal D_n^\star\) variant, the relative gap rose from \(109.16\%\) at initialization to
\(142.83\%\) at \(t=3\) and fell to \(0.376\%\) by the final solve. These occasional nonmonotone trajectories do not alter the decreasing median trend
observed in Figure~\ref{fig:100sdps}, but they illustrate the effect of aggressive cone elimination.

\subsection{Benchmark Problems from SDPLIB}

Here, we test Algorithm~\ref{algo} on selected SDPLIB instances, namely the Lov\'asz theta problems \texttt{theta1} and \texttt{theta2} and the Max-Cut
problems \texttt{mcp100} and \texttt{mcp250-1}--\texttt{mcp250-4}. We compare it with the iterative inner approximation method~\cite{liao2022iterative},
based on the cone \(\mathcal{FW}_\alpha^n\). Although the cited paper presents both inner and outer approximations, we use the inner scheme as the
baseline because the outer formulation requires \(\mathcal O(n^2)\) scalar equality constraints. For a given partition
\(\alpha=\{\alpha_1,\dots,\alpha_p\}\), the inner approximation subproblem is defined as follows:

\begin{table*}[b]
    \centering
    \caption{Relative objective gaps (\%) and runtimes (s) after ten approximation solves for Algorithm~\ref{algo} and the inner method~\eqref{inner_liao},
	with partitions $\alpha=\{5,\dots,5\}$ and $\beta=\{10,\dots,10\}$.}
    \label{tab:sdplib1}
    \renewcommand{\arraystretch}{1.1}
    %\resizebox{\textwidth}{!}{%
    \begin{tabular}{ccc cc cc cc cc}
        \toprule
        \multirow{2}{*}{Problem} & \multirow{2}{*}{$n$} & \multirow{2}{*}{$m$}
        & \multicolumn{2}{c}{$\mathcal{FW}_\alpha$}
        & \multicolumn{2}{c}{$\mathcal{FW}_\alpha$ \cite{liao2022iterative}}
        & \multicolumn{2}{c}{$\mathcal{FW}_\beta$}
        & \multicolumn{2}{c}{$\mathcal{FW}_\beta$ \cite{liao2022iterative}} \\
        \cmidrule(lr){4-5} \cmidrule(lr){6-7} \cmidrule(lr){8-9} \cmidrule(lr){10-11}
                  &     &     & Gap   & Time & Gap  & Time   & Gap  & Time & Gap  & Time   \\
        \midrule
        theta1    &  50 & 104 &  2.56 & 2.62 & 2.11 &   9.79 & 0.25 & 2.12 & 0.02 &   3.67 \\
        theta2    & 100 & 498 & 22.89 & 4.22 & 6.69 &  74.77 & 6.77 & 8.52 & 2.09 &  59.93 \\
        mcp100    & 100 & 100 &  1.88 & 2.45 & 2.08 &  42.18 & 0.51 & 1.81 & 1.03 &   7.65 \\
        mcp250-1  & 250 & 250 &  5.97 & 4.09 & 4.45 & 287.59 & 3.38 & 6.80 & 3.14 & 164.99 \\
        mcp250-2  & 250 & 250 &  4.91 & 6.08 & 6.35 & 268.42 & 2.38 & 7.69 & 3.65 & 177.26 \\
        mcp250-3  & 250 & 250 &  3.50 & 7.41 & 7.49 & 262.03 & 1.52 & 6.96 & 4.06 & 176.27 \\
        mcp250-4  & 250 & 250 &  2.42 & 8.00 & 6.71 & 250.75 & 0.97 & 6.79 & 3.78 & 178.39 \\
        \bottomrule
    \end{tabular}%
    %}
\end{table*}

\begin{equation}
	\label{inner_liao}
	\begin{aligned}
		U_t:=\min_{X_{ij}}\quad & \sum_{1\leq i<j\leq p}\langle \bar{C}_{ij} , X_{ij} \rangle \\
		\text { s.t. }\quad     & \sum_{1\leq i<j\leq p} \langle \bar{A}_{k,ij} , X_{ij} \rangle = b_k,\;k=1,\dots,m, \\
		                        & X_{ij}\in\mathbb{S}^{\alpha_i+\alpha_j}_+, \;\;\;1\leq i<j\leq p,
	\end{aligned}
\end{equation}
where \( \bar{C}_{ij} = E_{ij}^\alpha (V_t C V_t^\top) (E_{ij}^\alpha)^\top \) and
\( \bar{A}_{k,ij} = E_{ij}^\alpha (V_t A_k V_t^\top) (E_{ij}^\alpha)^\top \) for \( 1 \leq i < j \leq p \) and \( k = 1,\dots,m \).
The basis is initialized as \(V_0=I\). At iteration \(t\), the solution in the original coordinates is
\[
    X_t^\star = \sum_{1\leq i<j\leq p} V_t^\top (E_{ij}^\alpha)^\top X_{ij}^{t,\star} E_{ij}^\alpha V_t.
\]
The next basis \(V_{t+1}\) satisfies \(V_{t+1}^\top V_{t+1}=X_t^\star\). It can be obtained by Cholesky decomposition when \(X_t^\star\) is
positive definite, or by spectral decomposition. In these experiments, the inner approximation method uses the spectral factor for \(V_{t+1}\).

\begin{figure*}[p]
    \centering
    \includegraphics[width=0.97\textwidth]{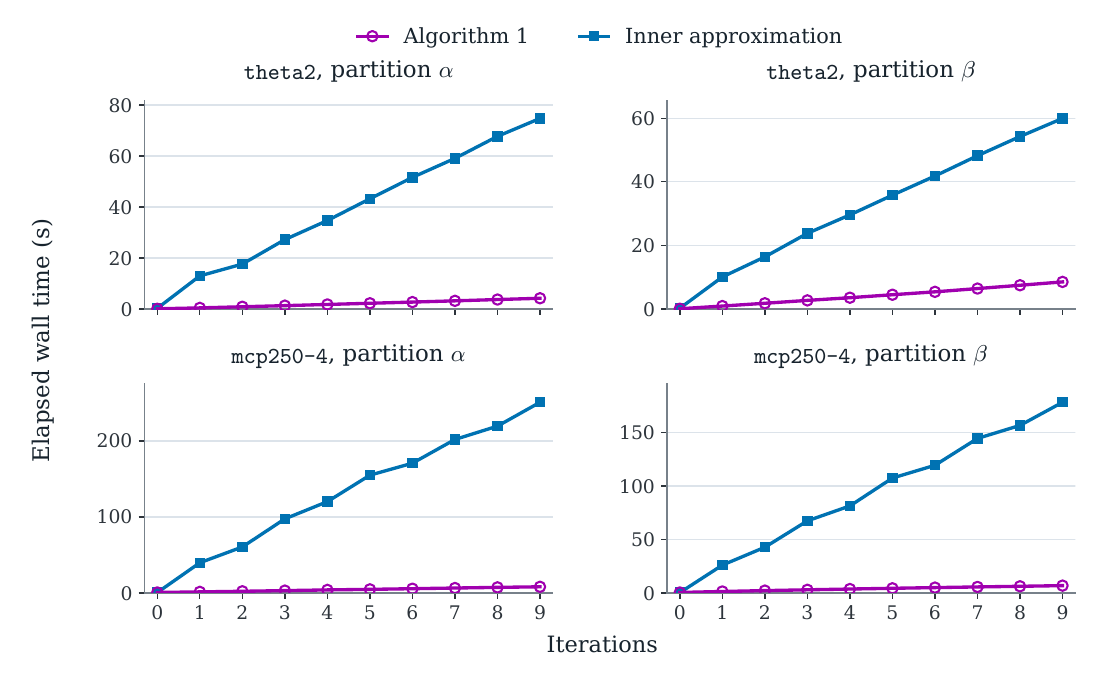}
    \caption{Elapsed wall time after each approximation solve for
	Algorithm~\ref{algo} and the inner approximation method on
	\texttt{theta2} and \texttt{mcp250-4}.}
    \label{fig:sdplib1-time}

    \vspace{12pt}

    \includegraphics[width=0.97\textwidth]{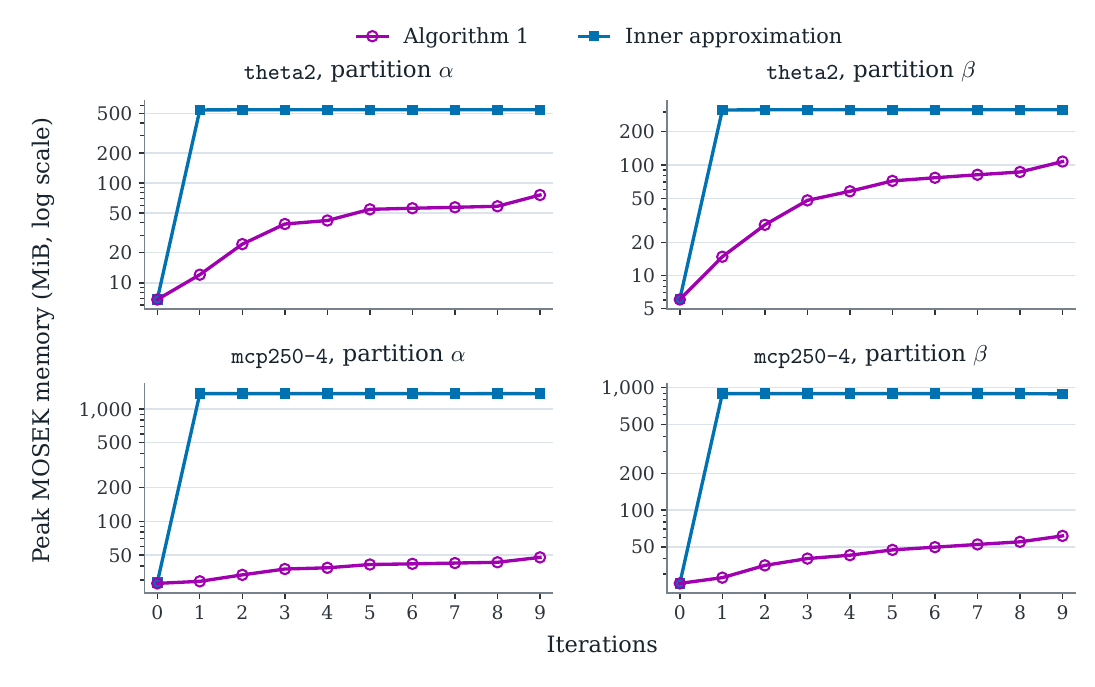}
    \caption{Peak memory reported by MOSEK after each approximation solve on
	\texttt{theta2} and \texttt{mcp250-4}. Algorithm~\ref{algo} reuses its
	model across iterations, and the inner method builds a new model at
	each iteration.}
    \label{fig:sdplib1-memory}
\end{figure*}

After a global basis update, all coefficient blocks for a data matrix \(A\) can be extracted from the same transformed matrix \(V_t A V_t^\top\). Forming
these \(n\times n\) matrices for \(A\in\{C,A_1,\dots,A_m\}\) using standard dense multiplication costs \(\mathcal{O}((m+1)n^3)\) operations.
Algorithm~\ref{algo} recomputes the coefficients for a single block of order \(r_{k_t}\), at a cost of \(\mathcal{O}((m+1)r_{k_t}n^2)\). For a uniform
partition, \(r_{k_t}=2n/p\) gives a cost of \(\mathcal{O}((m+1)n^3/p)\). For the trivial partition \(\alpha=\{1,\dots,1\}\), \(p=n\) and the cost is
\(\mathcal{O}((m+1)n^2)\). Thus, the single-block replacements in Algorithms~\ref{algo} and~\ref{algo2} reduce the dense arithmetic work for updating the
PSD coefficients by a factor of order \(n/r_{k_t}\) relative to forming the full transformed data matrices.

Each method performs ten approximation solves, including the initial solve. Reported runtimes include model assembly, updates, and the approximation solves.
For the inner method, the relative gap at iteration \(t\) is \(\mathrm{gap}_t = \bigl|(U_t-p^\star)/p^\star\bigr|\times100\%\), using the full SDP reference
value for \(p^\star\).

\begin{table*}[t]
    \centering
    \caption{Relative objective gaps (\%) and runtimes (s) after ten approximation solves for Algorithms~\ref{algo} and~\ref{algo2}, with partitions
	$\beta=\{10,\dots,10\}$ and $\gamma=\{20,\dots,20\}$.}
    \label{tab:sdplib2}
    \renewcommand{\arraystretch}{1.1}
    %\resizebox{\textwidth}{!}{%
        \begin{tabular}{ccc c cc cc cc}
            \toprule
            \multirow{2}{*}{Problem} & \multirow{2}{*}{$n$}
            & \multirow{2}{*}{$m$} & \multirow{2}{*}{$\alpha$}
            & \multicolumn{2}{c}{$\mathcal{FW}_\alpha$}
            & \multicolumn{2}{c}{$\mathcal{FW}_\alpha$-$\mathcal{DD}_n$}
            & \multicolumn{2}{c}{$\mathcal{FW}_\alpha$-$\mathcal{D}_n$} \\
            \cmidrule(lr){5-6} \cmidrule(lr){7-8} \cmidrule(lr){9-10}
            & & & & Gap & Time & Gap & Time & Gap & Time \\
            \midrule
            \multirow{2}{*}{mcp500-1} & \multirow{2}{*}{500} & \multirow{2}{*}{500}
                & $\beta$  & 5.77 &  19.38 & 6.27 &  12.43 &  6.98 &   9.01 \\
            & & & $\gamma$ & 3.07 &  56.25 & 4.04 &  27.35 &  4.34 &  26.82 \\
            \midrule
            \multirow{2}{*}{mcp500-2} & \multirow{2}{*}{500} & \multirow{2}{*}{500}
                & $\beta$  & 4.61 &  32.32 & 5.03 &  11.82 &  5.69 &  10.45 \\
            & & & $\gamma$ & 2.50 &  62.89 & 2.81 &  30.16 &  3.00 &  30.57 \\
            \midrule
            \multirow{2}{*}{mcp500-3} & \multirow{2}{*}{500} & \multirow{2}{*}{500}
                & $\beta$  & 3.32 &  35.20 & 3.38 &  11.94 &  3.62 &  10.51 \\
            & & & $\gamma$ & 1.39 &  57.50 & 1.49 &  32.21 &  1.55 &  31.62 \\
            \midrule
            \multirow{2}{*}{mcp500-4} & \multirow{2}{*}{500} & \multirow{2}{*}{500}
                & $\beta$  & 2.05 &  34.67 & 2.10 &  11.97 &  2.15 &  10.74 \\
            & & & $\gamma$ & 0.67 &  53.99 & 0.69 &  31.31 &  0.67 &  31.62 \\
            \midrule
            \multirow{2}{*}{maxG11} & \multirow{2}{*}{800} & \multirow{2}{*}{800}
                & $\beta$  & 3.07 &  74.82 & 3.07 &  27.48 &  3.07 &  20.79 \\
            & & & $\gamma$ & 0.69 & 124.65 & 0.69 &  56.17 &  0.70 &  55.34 \\
            \midrule
            \multirow{2}{*}{maxG51} & \multirow{2}{*}{1000} & \multirow{2}{*}{1000}
                & $\beta$  & 3.73 & 161.86 & 3.77 &  53.05 &  4.44 &  48.53 \\
            & & & $\gamma$ & 1.85 & 221.93 & 2.09 &  89.37 &  2.16 &  85.71 \\
            \midrule
            \multirow{2}{*}{maxG32} & \multirow{2}{*}{2000} & \multirow{2}{*}{2000}
                & $\beta$  & 9.95 & 493.08 & 9.96 & 118.12 & 10.06 & 116.01 \\
            & & & $\gamma$ & 3.76 & 596.02 & 3.80 & 165.27 &  3.80 & 170.41 \\
            \midrule
            \multirow{2}{*}{qpG11} & \multirow{2}{*}{1600} & \multirow{2}{*}{800}
                & $\beta$  & 3.16 & 198.79 & 3.15 &  39.16 &  3.15 &  40.05 \\
            & & & $\gamma$ & 0.71 & 203.00 & 0.71 &  75.36 &  0.71 &  77.22 \\
            \bottomrule
        \end{tabular}
    %}
\end{table*}

\begin{figure*}[p]
    \centering
    \includegraphics[width=0.91\textwidth]{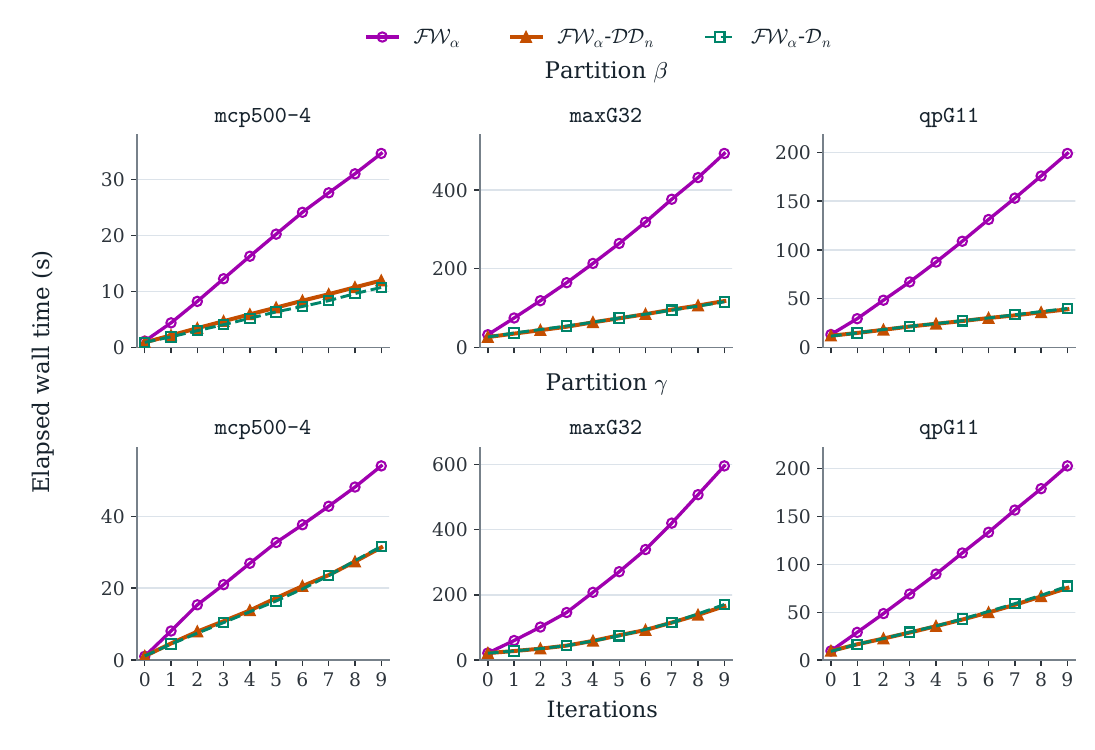}
    \caption{Elapsed wall time after each approximation solve for
	Algorithm~\ref{algo} and both variants of Algorithm~\ref{algo2} on
	\texttt{mcp500-4}, \texttt{maxG32}, and \texttt{qpG11}.}
    \label{fig:sdplib2-time}

    \vspace{8pt}

    \includegraphics[width=0.91\textwidth]{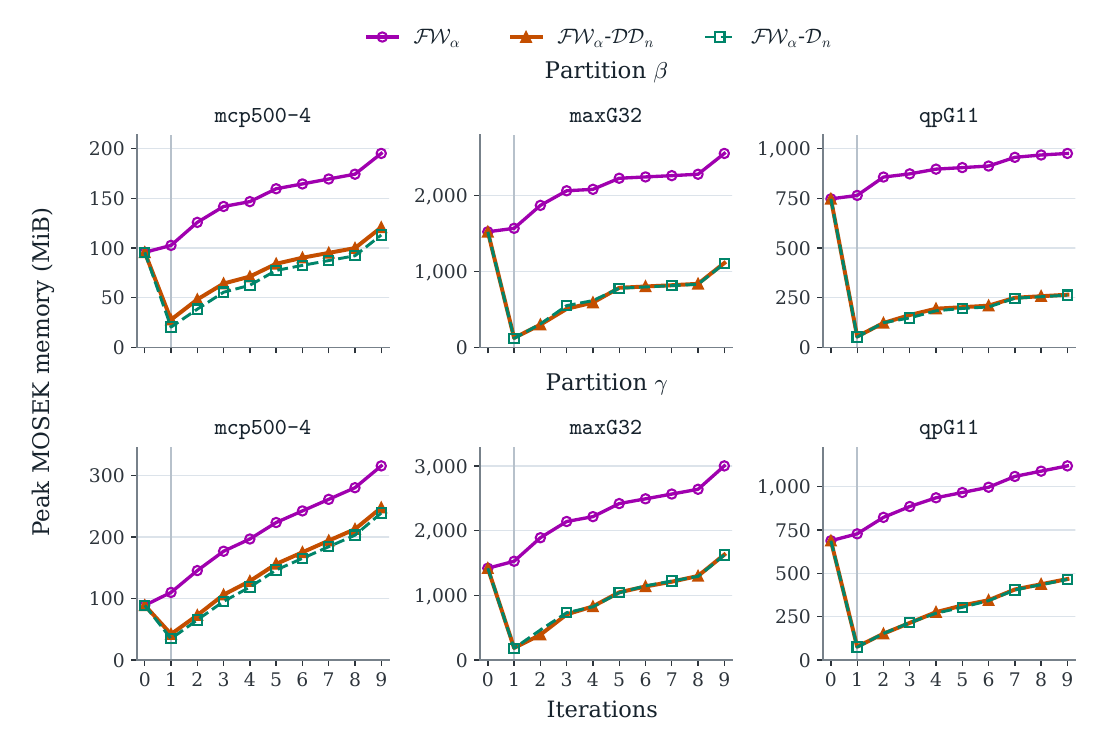}
    \caption{Peak memory reported by MOSEK after each approximation solve on
	\texttt{mcp500-4}, \texttt{maxG32}, and \texttt{qpG11}. The vertical line
	at \(t=1\) marks the first hybrid solve, when each hybrid variant begins
	a separate peak memory record.}
    \label{fig:sdplib2-memory}
\end{figure*}

Table~\ref{tab:sdplib1} shows that Algorithm~\ref{algo} is faster in every instance--partition combination, with a maximum speedup of about $70$. Its final
gaps are generally smaller on the Max-Cut instances, whereas the inner method is more accurate on the two Lov\'asz theta instances. The different update
strategies help explain this computational advantage. The global basis updates of the inner method can make the coefficient blocks dense from the second solve.
Algorithm~\ref{algo} updates only one block at a time, changing at most nine blocks in these runs and retaining the original structure of all others.
Figures~\ref{fig:sdplib1-time} and~\ref{fig:sdplib1-memory} reflect this difference: the inner method's memory rises sharply after its first basis update,
while Algorithm~\ref{algo} has lower memory usage and shorter runtimes. For example, on \texttt{theta2} with partition \(\beta\), Algorithm~\ref{algo}
reaches a relative gap of \(10\%\) or less after eight solves in \(6.43\)~s. The inner method reaches the same target after five solves in \(29.60\)~s.

We next compare Algorithms~\ref{algo} and~\ref{algo2} on the larger SDPLIB instances in Table~\ref{tab:sdplib2}, comprising Max-Cut problems and a
box-constrained quadratic programming relaxation. For Algorithm~\ref{algo2}, we set $(\rho_{\min},\rho_{\max})=(3\%,10\%)$, using the retention convention
introduced above. For example, on \texttt{maxG32} with partition \(\gamma\), both variants of Algorithm~\ref{algo2} select \(148\) of the \(4{,}950\) initial
PSD cones of order \(40\) and add one eigenvector cone, so the remaining iterations use only \(149\) PSD cones of the same order.

In Algorithm~\ref{algo2} with $\mathcal{DD}_n^\star$, data sparsity can be exploited to remove redundant pair inequalities in~\eqref{outer_DDn}. In both the
Max-Cut relaxations and \texttt{qpG11}, the constraint matrices $A_\ell$ are diagonal, so the off-diagonal entries of $S=C-\sum_{\ell=1}^m y_\ell A_\ell$
coincide with those of the sparse matrix $C$. More generally, let
\[\mathcal E= \bigl\{(i,j)\mid 1\leq i<j\leq n,\; C_{ij}\neq0\text{ or }(A_\ell)_{ij}\neq0 \text{ for some }\ell\in\{1,\dots,m\}\bigr\}. \]
For $(i,j)\notin\mathcal E$, we have $S_{ij}=0$, and the two pair inequalities $S_{ii}+S_{jj}\pm2S_{ij}\geq0$ follow from diagonal nonnegativity
($S_{ii}\geq 0$, $S_{jj}\geq 0$). We therefore impose only the $n$ diagonal inequalities and two pair inequalities for each $(i,j)\in\mathcal E$, giving
$n+2|\mathcal E|$ inequalities instead of $n^2$.

Both hybrid variants are faster than Algorithm~\ref{algo} in every instance--partition combination in Table~\ref{tab:sdplib2}, with speedups of up to about a
factor of five. The relative gaps decrease throughout the ten solves, and the hybrids generally finish with gaps close to those of Algorithm~\ref{algo}.
For all three methods, the coarser partition yields smaller final gaps and longer runtimes.

Removing redundant pair inequalities limits the size of the \(\mathcal{DD}_n^\star\) formulation and helps explain why the two hybrids have close runtimes in
most cases, as illustrated in Figure~\ref{fig:sdplib2-time}. For example, on \texttt{qpG11}, only \(4{,}800\) of the \(2{,}560{,}000\) inequalities are needed.
With partition \(\beta\), the peak memory reported by MOSEK over the hybrid iterations is about \(266\)~MiB for the \(\mathcal{DD}_n^\star\) variant and
\(263\)~MiB for the \(\mathcal D_n^\star\) variant, down from about \(747\)~MiB at initialization. Figure~\ref{fig:sdplib2-memory} shows that
Algorithm~\ref{algo} starts at the same memory level and reaches \(975\)~MiB by the final solve.

%%%%%%%%%%%%%%%%%%%%%%%%%%%%%%%%%%%%%%%%%%%%%%%%%%%%%%%%%%%%%%%%%%

\subsection{Random Large-Scale SDPs}

To assess scalability on dense problems, we test seven randomly generated SDPs with \(m=10\) equality constraints
and matrix sizes \(n=1000,1500,\dots,4000\). We use the uniform partitions \(\beta=\{10,\dots,10\}\) and \(\gamma=\{20,\dots,20\}\).
For Algorithm~\ref{algo2}, we set the retention proportions to \((\rho_{\min},\rho_{\max})=(2\%,5\%)\).
We allow at most ten approximation solves, including the initial solve, and stop if the relative gap falls below \(0.1\%\).

\begin{table*}[!t]
    \centering
    \caption{Comparison on randomly generated dense SDPs, reporting the initial bound $L_0$, final relative gap (\%),
	runtime (s), and reference SDP cost $-p^\star$.}
    \label{tab:sdplarge}
    \renewcommand{\arraystretch}{1.1}
	%\resizebox{\textwidth}{!}{%
    \begin{tabular}{ccc cc cc cc cc}
        \toprule
        \multirow{2}{*}{$n$} & \multirow{2}{*}{$\alpha$} & \multirow{2}{*}{$L_0$}
          & \multicolumn{2}{c}{$\mathcal{FW}_\alpha$}
          & \multicolumn{2}{c}{$\mathcal{FW}_\alpha$-$\mathcal{DD}_n$}
          & \multicolumn{2}{c}{$\mathcal{FW}_\alpha$-$\mathcal{D}_n$}
          & \multicolumn{2}{c}{SDP} \\
        \cmidrule(lr){4-5} \cmidrule(lr){6-7}
        \cmidrule(lr){8-9} \cmidrule(lr){10-11}
        & & & Gap & Time & Gap & Time & Gap & Time & Cost & Time \\
        \midrule
        \multirow{2}{*}{1000}
          & $\beta$  & 2.03e3 & 0.03 & 157.4 & 0.07 & 81.8 & 0.07 & 34.3
          & \multirow{2}{*}{5.27e3} & \multirow{2}{*}{26.9} \\
          & $\gamma$ & 3.84e3 & 0.03 & 30.5 & 0.04 & 32.2 & 0.04 & 15.7 & & \\
        \midrule
        \multirow{2}{*}{1500}
          & $\beta$  & $-1.38$e4 & $0.01$ & 414.9 & $0.01$ & 218.6 & $0.01$ & 82.3
          & \multirow{2}{*}{$-9.34$e3} & \multirow{2}{*}{81.5} \\
          & $\gamma$ & $-1.17$e4 & 0.06 & 85.6 & 0.07 & 75.1 & 0.07 & 34.7 & & \\
        \midrule
        \multirow{2}{*}{2000}
          & $\beta$  & $-1.15$e5 & 0.08 & 572.7 & 0.08 & 338.6 & 0.08 & 135.5
          & \multirow{2}{*}{$-9.69$e4} & \multirow{2}{*}{170.2} \\
          & $\gamma$ & $-1.08$e5 & 0.04 & 125.5 & 0.05 & 136.3 & 0.05 & 49.3 & & \\
        \midrule
        \multirow{2}{*}{2500}
          & $\beta$  & 2.69e4 & $0.01$ & 1187.4 & 0.10 & 598.1 & 0.10 & 225.1
          & \multirow{2}{*}{3.81e4} & \multirow{2}{*}{381.5} \\
          & $\gamma$ & 3.08e4 & 0.08 & 229.5 & 0.08 & 197.8 & 0.08 & 82.5 & & \\
        \midrule
        \multirow{2}{*}{3000}
          & $\beta$  & $-1.95$e5 & 0.08 & 1496.7 & 0.08 & 804.3 & 0.08 & 317.7
          & \multirow{2}{*}{$-1.68$e5} & \multirow{2}{*}{641.3} \\
          & $\gamma$ & $-1.87$e5 & 0.06 & 355.5 & 0.07 & 297.5 & 0.07 & 112.1 & & \\
        \midrule
        \multirow{2}{*}{3500}
          & $\beta$  & 2.65e5 & 0.10 & 1326.3 & 0.09 & 951.7 & 0.09 & 490.2
          & \multirow{2}{*}{2.97e5} & \multirow{2}{*}{1244.8} \\
          & $\gamma$ & 2.73e5 & 0.04 & 440.7 & 0.04 & 428.5 & 0.04 & 162.6 & & \\
        \midrule
        \multirow{2}{*}{4000}
          & $\beta$  & 1.15e5 & 0.08 & 3040.1 & $0.01$ & 1729.9 & $0.01$ & 501.2
          & \multirow{2}{*}{1.43e5} & \multirow{2}{*}{1572.3} \\
          & $\gamma$ & 1.24e5 & 0.09 & 699.0 & 0.10 & 622.4 & 0.10 & 246.7 & & \\
        \bottomrule
    \end{tabular}
	%}

	\vspace{8pt}

	\includegraphics[width=\textwidth]{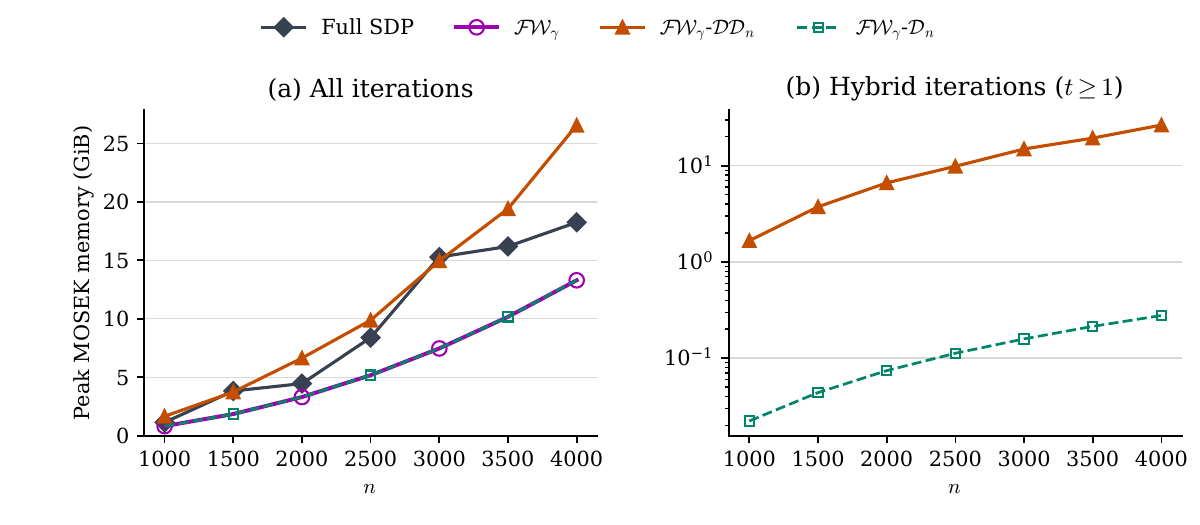}
    \captionof{figure}{Peak MOSEK memory on the dense SDP instances for partition $\gamma$. Panel (a) reports the maximum over the complete run,
    including the initial factor-width solve, with the full SDP as a baseline. Panel (b) reports the peak over iterations $t\geq 1$ for
	the two hybrid formulations on a logarithmic vertical scale.}
    \label{fig:dense-memory}

\end{table*}

All three approximation methods meet the gap target, with some final gaps rounding to \(0.10\%\) in Table~\ref{tab:sdplarge}. Under this common
stopping criterion, the \(\mathcal D_n^\star\) variant is the fastest approximation method in every comparison, with speedups of up to \(6.1\) over
Algorithm~\ref{algo}. The \(\mathcal{DD}_n^\star\) variant also improves on this baseline in most cases. For all three methods, the coarser partition
\(\gamma\) reduces runtime relative to \(\beta\). On every instance, Algorithm~\ref{algo} with \(\beta\) takes longer than the full SDP solve,
and the \(\mathcal D_n^\star\) variant with \(\gamma\) takes less time, with a speedup of up to \(7.7\).

At \(n=4000\), the initial relaxation has \(79{,}800\) PSD cones of order \(20\) under \(\beta\) and \(19{,}900\) of order \(40\) under \(\gamma\).
For the latter partition, both hybrid variants retain \(398\) coordinate cones and add one eigenvector cone, giving \(399\) PSD cones of order
\(40\) per hybrid subproblem. Panel~(b) of Figure~\ref{fig:dense-memory} shows the corresponding peak MOSEK memory over the hybrid iterations, with
\(26.54\)~GiB for the \(\mathcal{DD}_n^\star\) variant and \(0.28\)~GiB for the \(\mathcal D_n^\star\) variant. This gap reflects the size of the
polyhedral formulations. On these dense instances, the sparsity rule used for SDPLIB leaves all \(n^2\) inequalities in the \(\mathcal{DD}_n^\star\)
formulation, and the \(\mathcal D_n^\star\) formulation uses only the \(n\) diagonal inequalities. A similar memory gap occurs under \(\beta\).

Over all iterations, the \(\mathcal D_n^\star\) variant reaches its peak at the shared initial solve, explaining its near overlap with
Algorithm~\ref{algo} in panel~(a). For the \(\mathcal{DD}_n^\star\) variant, the hybrid iterations determine the overall peak. This higher memory
use accompanies a runtime saving at \(n=4000\) under \(\gamma\), where Table~\ref{tab:sdplarge} reports \(622.4\)~s for the variant and \(699.0\)~s
for Algorithm~\ref{algo}. The variant's peak is nearly twice the \(13.29\)~GiB used by Algorithm~\ref{algo} and exceeds the peak of the full SDP solve.

\subsection{Large-Scale Max-Cut SDPs}

\begin{table*}[!t]
    \centering
    \caption{Final relative gaps (\%) and runtimes (s) for Algorithms~\ref{algo} and~\ref{algo2} on the Max-Cut SDPs,
	together with the full SDP runtime (s).}
    \label{tab:mcp-large}
    \renewcommand{\arraystretch}{1.1}
    \begin{tabular}{cc rr rr rr r}
        \toprule
        \multirow{2}{*}{$n$} & \multirow{2}{*}{Partition}
          & \multicolumn{2}{c}{$\mathcal{FW}_\alpha$}
          & \multicolumn{2}{c}{$\mathcal{FW}_\alpha$-$\mathcal{DD}_n$}
          & \multicolumn{2}{c}{$\mathcal{FW}_\alpha$-$\mathcal{D}_n$}
          & \multirow{2}{*}{SDP time} \\
        \cmidrule(lr){3-4} \cmidrule(lr){5-6} \cmidrule(lr){7-8}
          & & Gap & Time & Gap & Time & Gap & Time & \\
        \midrule
        \multirow{3}{*}{1000}
          & $\beta$ & 0.89 & 64.6 & 0.89 & 34.1 & 0.89 & 21.9 & \multirow{3}{*}{7.0} \\
          & $\gamma$ & 0.71 & 40.9 & 0.72 & 31.4 & 0.72 & 19.4 & \\
          & $\delta$ & 0.52 & 18.4 & 0.53 & 13.5 & 0.53 & 9.3 & \\
        \midrule
        \multirow{3}{*}{2000}
          & $\beta$ & 0.96 & 402.1 & 0.94 & 128.9 & 0.94 & 91.0 & \multirow{3}{*}{44.8} \\
          & $\gamma$ & 0.77 & 165.5 & 0.77 & 73.9 & 0.77 & 54.7 & \\
          & $\delta$ & 0.82 & 65.1 & 0.83 & 44.0 & 0.83 & 30.7 & \\
        \midrule
        \multirow{3}{*}{3000}
          & $\beta$ & 0.99 & 1181.9 & 0.95 & 284.3 & 0.96 & 188.0 & \multirow{3}{*}{187.0} \\
          & $\gamma$ & 0.99 & 375.7 & 0.97 & 137.7 & 0.97 & 113.1 & \\
          & $\delta$ & 0.60 & 343.0 & 0.61 & 161.4 & 0.61 & 123.4 & \\
        \midrule
        \multirow{3}{*}{4000}
          & $\beta$ & 1.04 & 2599.1 & 1.01 & 524.1 & 1.00 & 361.7 & \multirow{3}{*}{469.6} \\
          & $\gamma$ & 0.93 & 978.0 & 0.91 & 369.7 & 0.91 & 292.8 & \\
          & $\delta$ & 0.74 & 644.0 & 0.74 & 319.1 & 0.74 & 253.9 & \\
        \midrule
        \multirow{3}{*}{5000}
          & $\beta$ & 1.18 & 4361.8 & 1.13 & 779.6 & 1.13 & 511.3 & \multirow{3}{*}{938.6} \\
          & $\gamma$ & 0.90 & 2236.5 & 0.89 & 736.7 & 0.89 & 607.3 & \\
          & $\delta$ & 0.88 & 1003.9 & 0.88 & 522.2 & 0.88 & 387.1 & \\
        \midrule
        \multirow{3}{*}{6000}
          & $\beta$ & 1.32 & 6779.0 & 1.26 & 1113.4 & 1.26 & 749.5 & \multirow{3}{*}{1743.5} \\
          & $\gamma$ & 0.90 & 4501.5 & 0.99 & 1114.7 & 0.99 & 922.6 & \\
          & $\delta$ & 0.73 & 2395.6 & 0.73 & 1218.3 & 0.73 & 1050.9 & \\
        \midrule
        \multirow{3}{*}{7000}
          & $\beta$ & 1.43 & 9847.9 & 1.35 & 1534.9 & 1.35 & 1068.0 & \multirow{3}{*}{2971.4} \\
          & $\gamma$ & 0.95 & 6749.0 & 0.92 & 2094.0 & 0.92 & 1585.2 & \\
          & $\delta$ & 0.79 & 3414.0 & 0.79 & 1704.1 & 0.79 & 1407.9 & \\
        \midrule
        \multirow{3}{*}{8000}
          & $\beta$ & 1.51 & 13197.8 & 1.45 & 2145.9 & 1.45 & 1468.2 & \multirow{3}{*}{4062.8} \\
          & $\gamma$ & 1.00 & 8787.3 & 0.98 & 2613.0 & 0.98 & 1936.8 & \\
          & $\delta$ & 0.84 & 4541.7 & 0.83 & 2059.6 & 0.83 & 1977.1 & \\
        \bottomrule
    \end{tabular}
\end{table*}

We next extend the scaling study to large-scale Max-Cut problems. For a graph with Laplacian \(\mathcal L_G\), a cut encoded by
\(s\in\{-1,1\}^n\) has weight \(\tfrac14s^\top\mathcal L_Gs\). Writing \(X=ss^\top\) and dropping the rank-one constraint gives the SDP
relaxation~\cite{goemans1995improved}:
\begin{equation}\label{sdp:maxcut}
    \begin{aligned}
        \max_{X\in\mathbb S^n}\quad & \tfrac14\langle\mathcal L_G,X\rangle \\
        \text{s.t.}\quad & \operatorname{diag}(X)=\boldsymbol{1}, \\
                        & X\succeq0.
    \end{aligned}
\end{equation}

Its optimal value is an upper bound on the maximum cut weight. In the minimization convention of~\eqref{sdp_p},
\(C=-\mathcal L_G/4\), \(A_i=e_ie_i^\top\), and \(b_i=1\) for \(i=1,\dots,n\).\footnote{The matrix \(I_n\) is primal-feasible and lies in
both \(\mathcal D_n\) and \(\mathcal{DD}_n\). Taking \(X_0=I_n\) therefore gives a finite lower bound \(L_t\geq-\langle C,I_n\rangle\) for
every hybrid subproblem.} The full Max-Cut SDP thus provides the reference objective \(-p^\star\).

\begin{figure*}[!t]
    \centering
    \includegraphics[width=0.98\textwidth]{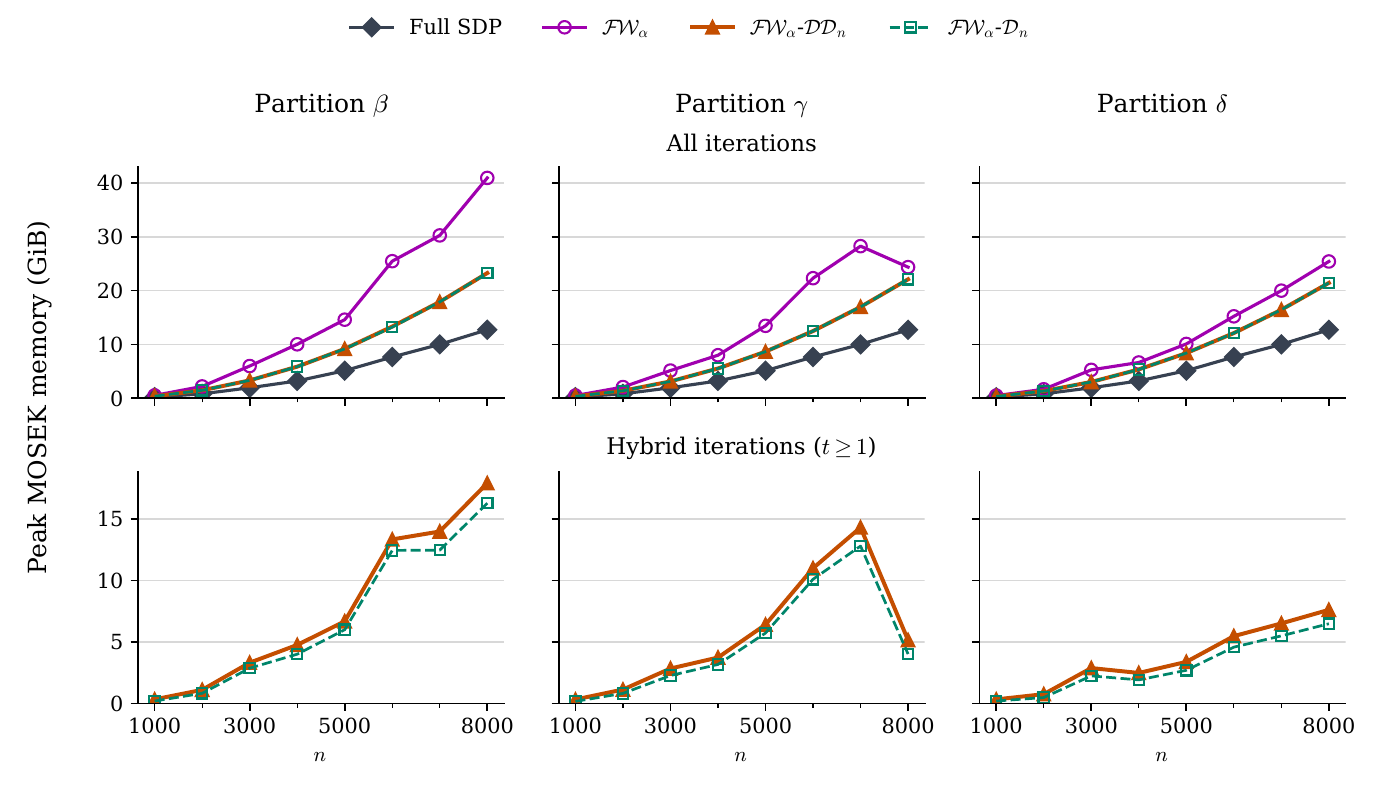}
    \captionof{figure}{Peak memory reported by MOSEK for the Max-Cut SDPs. The top row compares the peaks over all approximation solves with the
	peak of a full SDP solve. The two hybrid curves nearly coincide in the top row because the initial solve determines the peak in most cases.
    The bottom row shows the peaks over the hybrid iterations (\(t\geq1\)). The rows use different vertical scales.}
    \label{fig:mcp-memory}
    
	\vspace{8pt}

    \includegraphics[width=0.98\textwidth]{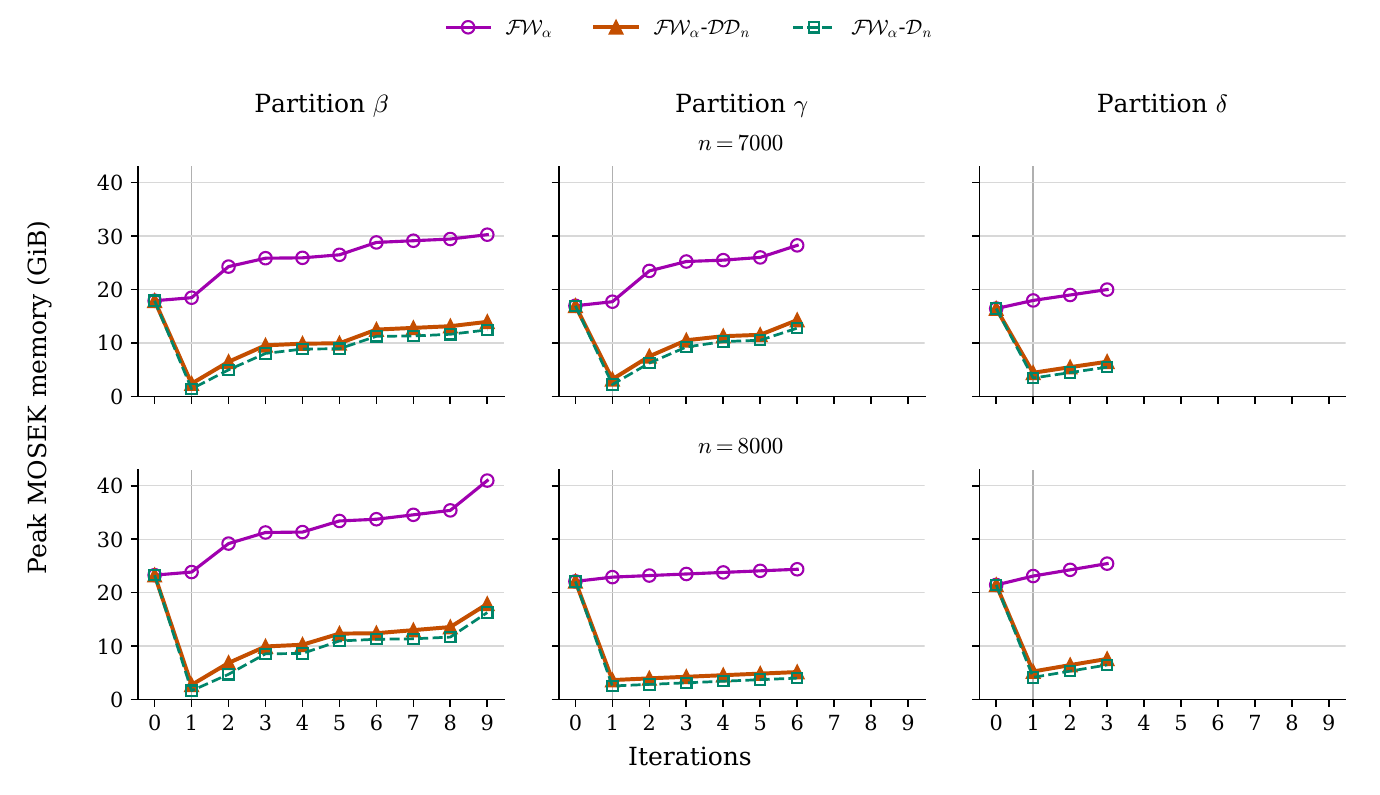}
    \caption{Running peak memory reported by MOSEK after each approximation solve at \(n=7000\) and \(n=8000\). The vertical line at
	\(t=1\) marks the transition to the hybrid subproblems, for which a separate running peak memory record is used.}
    \label{fig:mcp-memory-iterations}
\end{figure*}

The test instances are unit-weight Erd\H{o}s--R\'enyi graphs \(G(n,p_n)\), in which each pair of distinct vertices is joined independently with
probability \(p_n\). For \(n=1000,2000,\dots,8000\), we set \(p_n=200/(n-1)\) to keep the expected average degree at \(200\). The expected edge
count grows as \(100n\), while the expected edge density falls from about \(20\%\) to \(2.5\%\). At each size, we compare Algorithm~\ref{algo}
and both variants of Algorithm~\ref{algo2} on the same graph using the uniform partitions \(\beta=\{10,\dots,10\}\), \(\gamma=\{20,\dots,20\}\),
and \(\delta=\{40,\dots,40\}\). For Algorithm~\ref{algo2}, we set \((\rho_{\min},\rho_{\max})=(3\%,10\%)\). We allow at most ten approximation
solves, including the initial solve, and stop once the relative objective gap is at most \(1\%\).

With \(\gamma\) and \(\delta\), all methods attain the \(1\%\) gap target at every tested dimension (Table~\ref{tab:mcp-large}). With \(\beta\),
all methods attain the target through \(n=3000\), and the \(\mathcal D_n^\star\) variant also attains it at \(n=4000\). Both hybrid variants reduce
runtime relative to Algorithm~\ref{algo} at every size and partition. At \(n=1000\), the full SDP solve takes the least time. For each tested
\(n\geq3000\), both hybrids using \(\gamma\) or \(\delta\) attain the target in less time than the full SDP solve. For example, at \(n=8000\) with
\(\delta\), the \(\mathcal D_n^\star\) variant attains a \(0.83\%\) gap in \(1977\)~s, giving approximately \(2.3\times\) and \(2.1\times\) speedups
over Algorithm~\ref{algo} and the full SDP solve, respectively.

For the hybrid methods, the peak memory reported by MOSEK can occur during initialization (Figures~\ref{fig:mcp-memory}
and~\ref{fig:mcp-memory-iterations}). At \(n=8000\) with \(\delta\), both variants retain \(1{,}990\) of the \(19{,}900\) initial PSD cones of order
\(80\) and add one eigenvector cone, giving \(1{,}991\) cones of the same order in each hybrid subproblem. The \(\mathcal D_n^\star\) variant peaks
at \(21.44\)~GiB in the initial solve and at \(6.48\)~GiB over the hybrid iterations (\(t\geq1\)), while the full SDP peaks at \(12.73\)~GiB. The
sparsity-based pruning of redundant \(\mathcal{DD}_n^\star\) inequalities used in the SDPLIB experiments also applies here, keeping the two hybrid
memory profiles close.

\subsection{Limit Analysis}

Our final experiment examines how the lower bound and PSD violation evolve under simultaneous block replacement across many small cones.
We first recall the limit-analysis formulation and its finite-element discretization; further details can be found
in~\cite{ferradi2024steel,essousy2025outer}.

To formulate this problem, let \(V\subset\mathbb{R}^3\) denote the volume of a body, with boundary \(\Gamma=\Gamma_t\cup\Gamma_u\), where
\( \Gamma_t \) and \( \Gamma_u \) are the surfaces where the external traction $\bar{\boldsymbol{t}}$ and the displacement $\bar{\boldsymbol{u}}$
are imposed, respectively. Let $f_c$ denote the compressive strength limit of the material and $f_t$ its tensile strength limit. The continuous
form of the limit analysis problem is then expressed as:
\begin{equation}
	\label{LA1}
	\begin{aligned}
		\min_{\boldsymbol\sigma,\,\lambda} & \quad -\lambda \\
		\text{s.t.}\quad    & \operatorname{div}\boldsymbol{\sigma} = \boldsymbol{0}            &  & \text{in } V, \\
		                    & {\boldsymbol\sigma} {\boldsymbol n} = \lambda\bar{\boldsymbol{t}} &  & \text{on } \Gamma_t, \\
		                    & \sigma_l-f_t\leq 0                                                &  & \text{in } V, \\
		                    & -\sigma_m-f_c\leq 0                                               &  & \text{in } V,
	\end{aligned}
\end{equation}
where the objective variable $\lambda\in\mathbb{R}$ is a load factor to be maximized in the direction of external force $\bar{\boldsymbol{t}}$. The vector
$\boldsymbol{n}$ denotes the outward unit normal on the boundary. The unknown $\boldsymbol{\sigma}$ denotes a symmetric stress field
$\boldsymbol{\sigma}:V\to\mathbb{S}^3$, represented pointwise as the $3\times3$ symmetric matrix
\[
	\boldsymbol{\sigma} =
	\begin{bmatrix}
		\sigma_{11} & \sigma_{12} & \sigma_{13} \\
		\sigma_{12} & \sigma_{22} & \sigma_{23} \\
		\sigma_{13} & \sigma_{23} & \sigma_{33}
	\end{bmatrix},
\]
and the last two inequalities represent the Rankine yield criterion in terms of $\sigma_l$ and $\sigma_m$, the largest and the smallest eigenvalues
of the stress tensor, respectively.

Using the semidefinite form of the Rankine criterion, and a finite-element discretization $V = \bigcup_{i=1}^{n_v}V_i$ with tetrahedral elements
on which $\boldsymbol{\sigma}$ is piecewise affine (allowing separate vertex values on adjacent elements), the problem~\eqref{LA1} can
be formulated as a conic optimization problem of the form:
\begin{subequations}
	\label{LAD2}
	\begin{alignat}{3}
		\min_{\boldsymbol\sigma,\,\lambda} & \quad &  & -\lambda   &  & \label{LAD2a}  \\
		\text { s.t. }  & \quad &  & \operatorname{div}\boldsymbol{\sigma}=\boldsymbol{0}                 &  & \text {on all }V_i,\label{LAD2b} \\
		        & \quad &  & {\boldsymbol\sigma} {\boldsymbol n}=\lambda\bar{\boldsymbol{t}}              &  & \text {on } \Gamma_t,\label{LAD2c} \\
		        & \quad &  & \llbracket{\boldsymbol\sigma }\rrbracket_{ij} {\boldsymbol n}= {\mathbf 0}   &  & \text {on all } \Delta_{ij},\label{LAD2d} \\
		        & \quad &  & f_c\boldsymbol{I}_3+\boldsymbol{\sigma}_i^k\in\mathbb{S}_+^3\quad            &  & i=1,\dots,n_v,\;k=1,\dots,4,\label{LAD2e} \\
		        & \quad &  & f_t\boldsymbol{I}_3 -\boldsymbol{\sigma}_i^k\in\mathbb{S}_+^3\quad           &  & i=1,\dots,n_v,\;k=1,\dots,4,\label{LAD2f}
	\end{alignat}
\end{subequations}
where \( \llbracket \boldsymbol{\sigma} \rrbracket_{ij} = \boldsymbol{\sigma}_i - \boldsymbol{\sigma}_j \)
in~\eqref{LAD2d} ensures local equilibrium by enforcing the continuity of traction across each interior interface \( \Delta_{ij} \) between two
adjacent tetrahedral elements \( V_i \) and \( V_j \). The stress values \( \boldsymbol{\sigma}_i^k\in\mathbb{S}^3 \) used in
\eqref{LAD2e}--\eqref{LAD2f} denote the degrees of freedom of the stress tensor $\boldsymbol{\sigma}$ evaluated at the \( k \)-th vertex of the
\( i \)-th element.

Let $s_i^k \in \mathbb{R}^6$ denote the half-vectorization of the nodal stress tensor
$\boldsymbol{\sigma}_i^k \in \mathbb{S}^3$ ($k=1,\dots,4$), which we stack per element into
$s_i = ((s_i^1)^\top,\dots,(s_i^4)^\top)^\top \in \mathbb{R}^{24}$, and let $\operatorname{mat}:\mathbb{R}^6\to\mathbb{S}^3$ denote the inverse
half-vectorization map. Setting $x = (s_1^\top,\dots,s_{n_v}^\top,\lambda)^\top \in \mathbb{R}^n$ with $n=24n_v+1$, problem~\eqref{LAD2} can be
reformulated as
\begin{equation}
	\label{LADF_}
	\begin{aligned}
		\min_{x\in\mathbb{R}^n}\quad & c^\top x \\
		\text{s.t.}\quad             & A x = b, \\
		                             & M_i(x):=\operatorname{mat}(G_i x - h_i)\in\mathbb{S}_+^3, \qquad i=1,\dots,n_c,
	\end{aligned}
\end{equation}
where $c = (\boldsymbol{0},\dots,\boldsymbol{0},-1)^\top \in \mathbb{R}^n$, $A \in \mathbb{R}^{m\times n}$ and $b \in \mathbb{R}^m$ assemble the
equality constraints~\eqref{LAD2b}--\eqref{LAD2d}, and $G_i \in \mathbb{R}^{6\times n}$ and $h_i \in \mathbb{R}^6$ represent the $i$-th PSD
inequality in~\eqref{LAD2e}--\eqref{LAD2f} for $i=1,\dots,n_c$ with $n_c = 8n_v$. Conic solvers such as CVXOPT~\cite{vandenberghe2010cvxopt} and
SCS~\cite{scs} likewise represent symmetric matrix constraints in vectorized form, using solver-specific storage and scaling conventions.

For a $3\times3$ PSD cone, the trivial partition $\alpha=\{1,1,1\}$ is the only partition that yields a proper block factor-width-two outer
relaxation. The three $2\times2$ blocks in this relaxation leave limited scope for Algorithm~\ref{algo2} to reduce the block count within each
cone. We therefore apply the block-replacement rule of Algorithm~\ref{algo} directly to the primal formulation~\eqref{LADF_}. Since its objective
is $-\lambda$, each outer relaxation gives a lower bound on the minimum of this formulation. At iteration $t$, we impose the following block
constraints on each cone $i$:
\begin{equation}\label{eq__}
	U_{i,k}^t M_i(x)(U_{i,k}^t)^\top\in\mathbb{S}^2_+, \qquad k=1,2,3.
\end{equation}
At $t=0$, the matrices $U_{i,k}^0$ are the coordinate selectors $E_{pq}\in\mathbb{R}^{2\times3}$ for $1\leq p<q\leq3$. At each update $t\geq 1$,
for every cone $i$, a block $k_t(i)\in\arg\max_{k\in\{1,2,3\}}\lambda_{\min}\bigl(U_{i,k}^{t-1}M_i(x_{t-1}^\star)(U_{i,k}^{t-1})^\top\bigr)$ is
replaced by the matrix $U_{i,k_t(i)}^t\in\mathbb{R}^{2\times 3}$ whose rows are two orthonormal eigenvectors associated with the two smallest
eigenvalues of $M_i(x_{t-1}^\star)$, while the other two blocks remain unchanged.

For the numerical experiment, we consider the concrete-beam torsion example presented in~\cite{ferradi2024steel}, in which a beam with a
rectangular cross-section of $0.72\,\text{m}\times0.36\,\text{m}$ is subjected to a torsional moment of $0.2\,\text{MN}\cdot\text{m}$.
The material has compressive and tensile strength limits $f_c=50\,\text{MPa}$ and $f_t=200\,\text{MPa}$, respectively. Discretizing the
beam into $n_v=16{,}672$ linear tetrahedral elements gives $n=400{,}129$ degrees of freedom in both the SDP and its SOCP relaxations. The
resulting SDP contains $n_c=133{,}376$ PSD cones, whereas each SOCP relaxation uses $3n_c=400{,}128$ second-order cones. We solve both
formulations with an in-house interior-point solver based on the CVXOPT implementation~\cite{vandenberghe2010cvxopt}.

To measure PSD violation, we extend the single-cone distance of~\cite{blekherman2022sparse} to the Cartesian product of the $n_c$ PSD cones,
\begin{equation}\label{dist2}
	\operatorname{dist}_F^t\bigl((M_1(x_t^\star),\dots,M_{n_c}(x_t^\star)),\,\mathbb{S}_+^3\times\cdots\times\mathbb{S}_+^3\bigr)=
	\sqrt{\sum_{i=1}^{n_c}\sum_{j=1}^{m_i} \bigl(\lambda_j^{(i)}\bigr)^2},
\end{equation}
where $m_i$ denotes the number of negative eigenvalues $\lambda_j^{(i)}$ of $M_i(x_t^\star)$ at iteration $t$.

\begin{figure*}[t]
	\centering
	\begin{subfigure}[t]{0.49\textwidth}
		\centering
		\includegraphics[width=\textwidth]{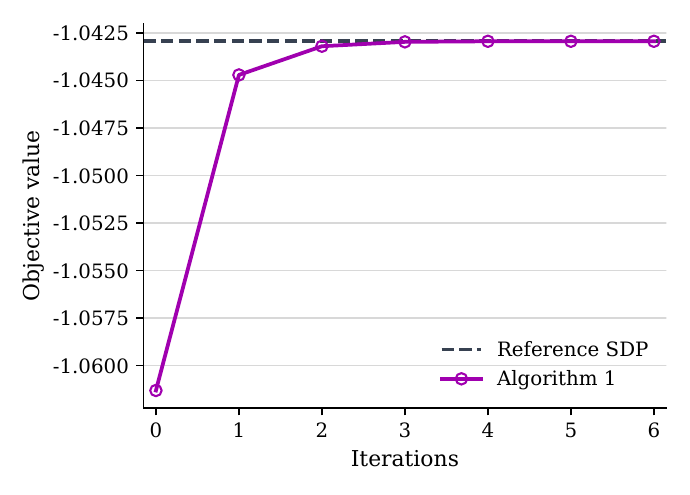}
		\caption{}
		\label{LA_fig1}
	\end{subfigure}
	\hfill
	\begin{subfigure}[t]{0.49\textwidth}
		\centering
		\includegraphics[width=\textwidth]{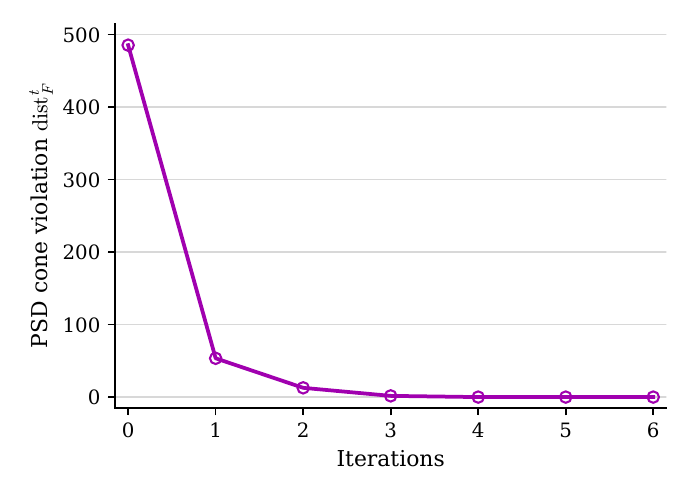}
		\caption{}
		\label{LA_fig2}
	\end{subfigure}
	\caption{Algorithm~\ref{algo} applied to problem~\eqref{LAD2}.
		(a) Evolution of the objective value of Algorithm~\ref{algo} together with the reference SDP cost.
		(b) Evolution of the violation of the PSD cone measured by the distance~\eqref{dist2}.}
	\label{LA_fig}
\end{figure*}

Figure~\ref{LA_fig} summarizes seven approximation solves. The lower bound improves over the first few updates and then levels off close to the
reference SDP value (Figure~\ref{LA_fig1}). The PSD violation drops from approximately $485$ at the initial approximation to $1.7$ after three
updates and remains close to zero from the fourth update onward (Figure~\ref{LA_fig2}).

%==========================================================================================================================================

\section{Conclusions}\label{sec5}

We presented two iterative outer-approximation algorithms for SDPs based on block factor-width-two matrices. Algorithm~\ref{algo} provides the
underlying block-replacement framework, initialized from a block factor-width-two relaxation. Building on this framework, the hybrid
Algorithm~\ref{algo2} retains a controlled subset of the initial PSD blocks and adds an eigenvector block together with polyhedral constraints
from $\mathcal D_n^\star$ or $\mathcal{DD}_n^\star$. Subsequent updates keep the number and orders of the PSD blocks fixed. Our analysis identifies
sufficient inactivity conditions for bound monotonicity and establishes spectral objective-error estimates together with a conditional convergence
criterion.

On the selected SDPLIB instances, Algorithm~\ref{algo} required less time than the tested iterative inner approximation
method~\cite{ahmadi2017sum,liao2022iterative}, with accuracy depending on the problem family, and used substantially less memory on the
two profiled cases. Across the SDPLIB, dense, and
large-scale Max-Cut benchmarks, the hybrid variants generally achieved objective gaps comparable to Algorithm~\ref{algo} at lower runtimes.
In the hybrid subproblems, memory usage can also be substantially lower than in Algorithm~\ref{algo}, though it depends strongly on problem
structure: on dense instances, the $\mathcal D_n^\star$ variant uses much less memory than the $\mathcal{DD}_n^\star$ variant, whereas pruning
redundant inequalities brings their memory profiles close on sparse instances. Nevertheless, the shared initial solve can still determine the
overall peak memory. The limit-analysis application further illustrates the replacement framework on problems with many small PSD cones.
These results show how partition and block-retention choices can balance bound quality against computation time and memory.

\backmatter

%\noindent{\bf Data availability} All data available upon request to the corresponding author.
\vspace{0.3cm}

%\noindent{\bf Funding} No funding to be declared.
\noindent{\bf Data availability} The data supporting the findings of this study are available from the corresponding author upon request.

\section*{Declarations}

 {\bf Conflict of interest} The authors have no conflicts of interest.\vspace{0.3cm}

%------------ This is the one to uncomment

\bibliography{sn-bibliography}% common bib file

\begin{thebibliography}{59}
\providecommand{\natexlab}[1]{#1}
\providecommand{\url}[1]{{#1}}
\providecommand{\urlprefix}{URL }
\providecommand{\doi}[1]{\url{https://doi.org/#1}}
\providecommand{\eprint}[2][]{\url{#2}}
 \bibcommenthead

\bibitem[{Ahmadi and Hall(2017)}]{ahmadi2017sum}
Ahmadi AA, Hall G (2017) Sum of squares basis pursuit with linear and second
  order cone programming. Algebraic and Geometric Methods in Discrete
  Mathematics 685:27--53

\bibitem[{Ahmadi and Majumdar(2014)}]{ahmadi2014dsos}
Ahmadi AA, Majumdar A (2014) {DSOS} and {SDSOS} optimization: {LP} and
  {SOCP}-based alternatives to sum of squares optimization. In: 2014 48th
  Annual Conference on Information Sciences and Systems (CISS), IEEE, pp 1--5

\bibitem[{Ahmadi et~al(2017)Ahmadi, Dash, and Hall}]{ahmadi2017optimization}
Ahmadi AA, Dash S, Hall G (2017) Optimization over structured subsets of
  positive semidefinite matrices via column generation. Discrete Optimization
  24:129--151

\bibitem[{Alizadeh and Goldfarb(2003)}]{alizadeh2003second}
Alizadeh F, Goldfarb D (2003) Second-order cone programming. Mathematical
  Programming 95(1):3--51

\bibitem[{Barker and Carlson(1975)}]{barker1975cones}
Barker G, Carlson D (1975) Cones of diagonally dominant matrices. Pacific
  Journal of Mathematics 57(1):15--32

\bibitem[{Barratt et~al(2026)Barratt, Nobel, and Diamond}]{barratt2026moreau}
Barratt S, Nobel P, Diamond S (2026) {Moreau}: {GPU}-native differentiable
  optimization. Software, \urlprefix\url{https://moreau.so}

\bibitem[{Bertsimas and Cory-Wright(2020)}]{bertsimas2020polyhedral}
Bertsimas D, Cory-Wright R (2020) On polyhedral and second-order cone
  decompositions of semidefinite optimization problems. Operations Research
  Letters 48(1):78--85. \doi{10.1016/j.orl.2019.12.003}

\bibitem[{Bisbos and Pardalos(2007)}]{bisbos2007second}
Bisbos CD, Pardalos PM (2007) Second-order cone and semidefinite
  representations of material failure criteria. Journal of Optimization Theory
  and Applications 134:275--301

\bibitem[{Blekherman et~al(2022)Blekherman, Dey, Molinaro, and
  Sun}]{blekherman2022sparse}
Blekherman G, Dey SS, Molinaro M, et~al (2022) Sparse {PSD} approximation of
  the {PSD} cone. Mathematical Programming 191(2):981--1004

\bibitem[{Boman et~al(2005)Boman, Chen, Parekh, and Toledo}]{boman2005factor}
Boman EG, Chen D, Parekh O, et~al (2005) On factor width and symmetric
  {H}-matrices. Linear Algebra and Its Applications 405:239--248

\bibitem[{Borchers(1999)}]{borchers1999sdplib}
Borchers B (1999) {SDPLIB} 1.2, a library of semidefinite programming test
  problems. Optimization Methods and Software 11(1--4):683--690

\bibitem[{Boyd and Vandenberghe(2004)}]{boyd2004convex}
Boyd S, Vandenberghe L (2004) Convex Optimization. Cambridge University Press

\bibitem[{Boyd et~al(1994)Boyd, El~Ghaoui, Feron, and
  Balakrishnan}]{boyd1994linear}
Boyd S, El~Ghaoui L, Feron E, et~al (1994) Linear Matrix Inequalities in System
  and Control Theory. SIAM

\bibitem[{Buchheim and Wiegele(2013)}]{buchheim2013semidefinite}
Buchheim C, Wiegele A (2013) Semidefinite relaxations for non-convex quadratic
  mixed-integer programming. Mathematical Programming 141(1):435--452

\bibitem[{Burer and Monteiro(2003)}]{burer2003nonlinear}
Burer S, Monteiro RDC (2003) A nonlinear programming algorithm for solving
  semidefinite programs via low-rank factorization. Mathematical Programming
  95(2):329--357

\bibitem[{Burer and Monteiro(2005)}]{burer2005local}
Burer S, Monteiro RDC (2005) Local minima and convergence in low-rank
  semidefinite programming. Mathematical Programming 103(3):427--444

\bibitem[{Chen et~al(2024)Chen, Tse, Nobel, Goulart, and
  Boyd}]{chen2024cuclarabel}
Chen Y, Tse D, Nobel P, et~al (2024) {CuClarabel}: {GPU} acceleration for a
  conic optimization solver. arXiv preprint
  {\href{https://arxiv.org/abs/2412.19027}{{arXiv:2412.19027}}}

\bibitem[{Cheung(2013)}]{cheung2013preprocessing}
Cheung YL (2013) Preprocessing and reduction for semidefinite programming via
  facial reduction: theory and practice. PhD thesis, University of Waterloo

\bibitem[{Dantzig et~al(1959)Dantzig, Fulkerson, and
  Johnson}]{dantzig1959linear}
Dantzig GB, Fulkerson DR, Johnson SM (1959) On a linear-programming,
  combinatorial approach to the traveling-salesman problem. Operations Research
  7(1):58--66

\bibitem[{Ding and Grimmer(2023)}]{ding2023revisiting}
Ding L, Grimmer B (2023) Revisiting spectral bundle methods: primal-dual
  (sub)linear convergence rates. SIAM Journal on Optimization 33(2):1305--1332.
  \doi{10.1137/21M1402340}

\bibitem[{Essousy and Ferradi(2025)}]{essousy2025outer}
Essousy Y, Ferradi MK (2025) Outer-iterative approximation of semidefinite
  programming for limit analysis. In: 2025 11th International Conference on
  Optimization and Applications (ICOA), IEEE, pp 1--6

\bibitem[{Essousy and Ferradi(2026)}]{essousy2026gpu}
Essousy Y, Ferradi MK (2026) A {GPU} interior-point solver with macro-element
  condensation for equilibrium-based plasticity. arXiv preprint
  {\href{https://arxiv.org/abs/2611.25386}{{arXiv:2611.25386}}}

\bibitem[{Ferradi et~al(2024)Ferradi, Fliscounakis, and
  Cespedes}]{ferradi2024steel}
Ferradi MK, Fliscounakis A, Cespedes X (2024) Steel optimization for reinforced
  concrete using an equilibrium-based formulation. Structural and
  Multidisciplinary Optimization 67(7):116

\bibitem[{Fujisawa et~al(1997)Fujisawa, Kojima, and
  Nakata}]{fujisawa1997exploiting}
Fujisawa K, Kojima M, Nakata K (1997) Exploiting sparsity in primal-dual
  interior-point methods for semidefinite programming. Mathematical Programming
  79:235--253

\bibitem[{Goemans and Williamson(1995)}]{goemans1995improved}
Goemans MX, Williamson DP (1995) Improved approximation algorithms for maximum
  cut and satisfiability problems using semidefinite programming. Journal of
  the ACM 42(6):1115--1145

\bibitem[{Gomory(2009)}]{gomory2009outline}
Gomory RE (2009) Outline of an algorithm for integer solutions to linear
  programs and an algorithm for the mixed integer problem. In: J{\"u}nger M,
  Liebling TM, Naddef D, et~al (eds) 50 Years of Integer Programming
  1958--2008: From the Early Years to the State-of-the-Art. Springer, p 77--103

\bibitem[{Han et~al(2024)Han, Lin, Liu, Chen, Deng, Ge, and
  Ye}]{han2024accelerating}
Han Q, Lin Z, Liu H, et~al (2024) Accelerating low-rank factorization-based
  semidefinite programming algorithms on {GPU}. arXiv preprint
  {\href{https://arxiv.org/abs/2407.15049}{{arXiv:2407.15049}}}

\bibitem[{Helmberg and Rendl(2000)}]{helmberg2000spectral}
Helmberg C, Rendl F (2000) A spectral bundle method for semidefinite
  programming. SIAM Journal on Optimization 10(3):673--696.
  \doi{10.1137/S1052623497328987}

\bibitem[{Karisch and Rendl(1998)}]{karisch1998semidefinite}
Karisch SE, Rendl F (1998) Semidefinite programming and graph equipartition.
  In: Pardalos PM, Wolkowicz H (eds) Topics in Semidefinite and Interior-Point
  Methods, vol~18. American Mathematical Society, p 77--95

\bibitem[{Konno et~al(2002)Konno, Gotoh, Uno, and Yuki}]{konno2002cutting}
Konno H, Gotoh Jy, Uno T, et~al (2002) A cutting plane algorithm for
  semi-definite programming problems with applications to failure discriminant
  analysis. Journal of Computational and Applied Mathematics 146(1):141--154

\bibitem[{Krishnan and Mitchell(2006)}]{krishnan2006semidefinite}
Krishnan K, Mitchell JE (2006) A semidefinite programming based polyhedral cut
  and price approach for the maxcut problem. Computational Optimization and
  Applications 33(1):51--71

\bibitem[{Kungurtsev and Marecek(2020)}]{kungurtsev2020two}
Kungurtsev V, Marecek J (2020) A two-step pre-processing for semidefinite
  programming. In: Braatz RD, Chung CC (eds) 2020 59th IEEE Conference on
  Decision and Control (CDC), IEEE, pp 384--389

\bibitem[{Lanckriet et~al(2004)Lanckriet, Cristianini, Bartlett, El~Ghaoui, and
  Jordan}]{lanckriet2004learning}
Lanckriet GRG, Cristianini N, Bartlett P, et~al (2004) Learning the kernel
  matrix with semidefinite programming. Journal of Machine Learning Research
  5:27--72

\bibitem[{Liao and Zheng(2022)}]{liao2022iterative}
Liao FY, Zheng Y (2022) Iterative inner/outer approximations for scalable
  semidefinite programs using block factor-width-two matrices. In: Valcher ME,
  Serrani A (eds) 2022 IEEE 61st Conference on Decision and Control (CDC),
  IEEE, pp 7591--7597

\bibitem[{Lu and Yang(2025)}]{lu2025overview}
Lu H, Yang J (2025) An overview of {GPU}-based first-order methods for linear
  programming and extensions. arXiv preprint
  {\href{https://arxiv.org/abs/2506.02174}{{arXiv:2506.02174}}}

\bibitem[{Mehrotra(1992)}]{mehrotra1992implementation}
Mehrotra S (1992) On the implementation of a primal-dual interior point method.
  SIAM Journal on Optimization 2(4):575--601

\bibitem[{Monteiro et~al(2026)Monteiro, Sujanani, and
  Cifuentes}]{monteiro2026lowrank}
Monteiro RDC, Sujanani A, Cifuentes D (2026) A low-rank augmented {Lagrangian}
  method for large-scale semidefinite programming based on a hybrid
  convex-nonconvex approach. Mathematical Programming
  \doi{10.1007/s10107-026-02338-0}

\bibitem[{{MOSEK ApS}(2025)}]{aps2019mosek}
{MOSEK ApS} (2025) {MOSEK} Optimizer {API} for {C}.
  \urlprefix\url{https://docs.mosek.com/11.0/capi/index.html}, {Version} 11.0

\bibitem[{O'Donoghue et~al(2016)O'Donoghue, Chu, Parikh, and
  Boyd}]{odonoghue2016conic}
O'Donoghue B, Chu E, Parikh N, et~al (2016) Conic optimization via operator
  splitting and homogeneous self-dual embedding. Journal of Optimization Theory
  and Applications 169(3):1042--1068. \doi{10.1007/s10957-016-0892-3}

\bibitem[{O'Donoghue et~al(2025)O'Donoghue, Chu, Parikh, and Boyd}]{scs}
O'Donoghue B, Chu E, Parikh N, et~al (2025) {SCS}: Splitting conic solver,
  version 3.2.9. \url{https://github.com/cvxgrp/scs}

\bibitem[{Permenter and Parrilo(2018)}]{permenter2018partial}
Permenter F, Parrilo P (2018) Partial facial reduction: simplified, equivalent
  {SDPs} via approximations of the {PSD} cone. Mathematical Programming
  171:1--54

\bibitem[{Roig-Solvas and Sznaier(2022)}]{roig2022globally}
Roig-Solvas B, Sznaier M (2022) A globally convergent {LP} and {SOCP}-based
  algorithm for semidefinite programming. arXiv preprint
  {\href{https://arxiv.org/abs/2202.12374}{{arXiv:2202.12374}}}

\bibitem[{Smith et~al(2012)Smith, Gondzio, and Hall}]{smith2012gpu}
Smith E, Gondzio J, Hall J (2012) {GPU} acceleration of the matrix-free
  interior point method. In: Wyrzykowski R, Dongarra J, Karczewski K, et~al
  (eds) Parallel Processing and Applied Mathematics, Lecture Notes in Computer
  Science, vol 7203. Springer, pp 681--689

\bibitem[{Sootla et~al(2019)Sootla, Zheng, and
  Papachristodoulou}]{sootla2019block}
Sootla A, Zheng Y, Papachristodoulou A (2019) Block factor-width-two matrices
  in semidefinite programming. In: Garofalo F, Glielmo L (eds) 2019 18th
  European Control Conference (ECC), IEEE, pp 1981--1986

\bibitem[{Sotirov(2012)}]{sotirov2012sdp}
Sotirov R (2012) {SDP} relaxations for some combinatorial optimization
  problems. In: Anjos MF, Lasserre JB (eds) Handbook on Semidefinite, Conic and
  Polynomial Optimization. Springer, p 795--819

\bibitem[{Sturm(1999)}]{sturm1999using}
Sturm JF (1999) Using {SeDuMi} 1.02, a {MATLAB} toolbox for optimization over
  symmetric cones. Optimization Methods and Software 11(1--4):625--653

\bibitem[{Tu and Wang(2014)}]{tu2014practical}
Tu S, Wang J (2014) Practical first order methods for large scale semidefinite
  programming. Tech. rep., University of California, Berkeley

\bibitem[{Vandenberghe(2010)}]{vandenberghe2010cvxopt}
Vandenberghe L (2010) The {CVXOPT} linear and quadratic cone program solvers.
  \urlprefix\url{https://www.seas.ucla.edu/~vandenbe/publications/coneprog.pdf}

\bibitem[{Vandenberghe and Andersen(2015)}]{vandenberghe2015chordal}
Vandenberghe L, Andersen MS (2015) Chordal graphs and semidefinite
  optimization. Foundations and Trends{\textregistered} in Optimization
  1(4):241--433

\bibitem[{Vandenberghe and Boyd(1996)}]{vandenberghe1996semidefinite}
Vandenberghe L, Boyd S (1996) Semidefinite programming. SIAM Review
  38(1):49--95

\bibitem[{Waki and Muramatsu(2013)}]{waki2013facial}
Waki H, Muramatsu M (2013) Facial reduction algorithms for conic optimization
  problems. Journal of Optimization Theory and Applications 158(1):188--215

\bibitem[{Wang et~al(2021)Wang, Tanaka, and Yoshise}]{wang2021polyhedral}
Wang Y, Tanaka A, Yoshise A (2021) Polyhedral approximations of the
  semidefinite cone and their application. Computational Optimization and
  Applications 78:893--913

\bibitem[{Wen et~al(2010)Wen, Goldfarb, and Yin}]{wen2010alternating}
Wen Z, Goldfarb D, Yin W (2010) Alternating direction augmented {Lagrangian}
  methods for semidefinite programming. Mathematical Programming Computation
  2(3):203--230

\bibitem[{Wright(1997)}]{wright1997primal}
Wright SJ (1997) Primal-Dual Interior-Point Methods. SIAM

\bibitem[{Yamashita et~al(2003)Yamashita, Fujisawa, and
  Kojima}]{yamashita2003implementation}
Yamashita M, Fujisawa K, Kojima M (2003) Implementation and evaluation of
  {SDPA} 6.0 (semidefinite programming algorithm 6.0). Optimization Methods and
  Software 18(4):491--505

\bibitem[{Yang et~al(2015)Yang, Sun, and Toh}]{yang2015sdpnal}
Yang L, Sun D, Toh KC (2015) {SDPNAL+}: a majorized semismooth {Newton-CG}
  augmented {Lagrangian} method for semidefinite programming with nonnegative
  constraints. Mathematical Programming Computation 7(3):331--366.
  \doi{10.1007/s12532-015-0082-6}

\bibitem[{Yurtsever et~al(2021)Yurtsever, Tropp, Fercoq, Udell, and
  Cevher}]{yurtsever2021scalable}
Yurtsever A, Tropp JA, Fercoq O, et~al (2021) Scalable semidefinite
  programming. SIAM Journal on Mathematics of Data Science 3(1):171--200.
  \doi{10.1137/19M1305045}

\bibitem[{Zheng et~al(2021)Zheng, Fantuzzi, and
  Papachristodoulou}]{zheng2021chordal}
Zheng Y, Fantuzzi G, Papachristodoulou A (2021) Chordal and factor-width
  decompositions for scalable semidefinite and polynomial optimization. Annual
  Reviews in Control 52:243--279

\bibitem[{Zheng et~al(2023)Zheng, Sootla, and
  Papachristodoulou}]{zheng2022block}
Zheng Y, Sootla A, Papachristodoulou A (2023) Block factor-width-two matrices
  and their applications to semidefinite and sum-of-squares optimization. IEEE
  Transactions on Automatic Control 68(2):943--958

\end{thebibliography}


\end{document}